# Superprocess model for eDNA dynamics in river networks coupled with an observation system: uncertainty analysis and application

Hidekazu Yoshioka[1, *]

[1]Japan Advanced Institute of Science and Technology, 1-1 Asahidai, Nomi, Ishikawa 923-1292, Japan. ORCID: 0000-0002-5293-3246

* Corresponding author: yoshih@jaist.ac.jp

***Abstract*** Modeling environmental DNA (eDNA) dynamics is crucial for understanding biological population dynamics in river networks. In particular, the extent to which fluctuations and uncertainties in a model affect the quantification of eDNA concentrations within a network remains unknown. In this study, we propose a novel stochastic partial differential equation model for eDNA dynamics in river networks based on superprocesses in a network domain. In addition to its ability to describe spatiotemporally fluctuating eDNA dynamics, this model possesses a (semi)closed-form Laplace functional. Furthermore, this characteristic property is preserved even when the model is coupled with an observation system based on the processing of eDNA concentrations that potentially contain errors. We demonstrate the well-posedness of the proposed model, present a method for assessing model uncertainty based on the Hansen–Sargent framework of robust optimal control, and explicitly solve the infinite-dimensional Hamilton–Jacobi–Bellman equation that governs this framework. Here, the Laplace functional plays a useful role. Finally, as an application example, we examine the upstream migration of fish in rivers based on real-world data.

# 1. Introduction

## 1.1 Background

### 1.1.1 Environmental DNA dynamics

Environmental DNA (eDNA) refers to DNA existing in environments such as water, air or soil, and “eDNA methods” are techniques based on this that are used to determine the presence or absence of organisms and to quantify their abundance (e.g., Taberlet et al., 2012). The eDNA method involves sampling DNA from the environment, followed by laboratory analysis. The advantages of eDNA methods over traditional survey methods, such as catch and visual surveys, are that they are noninvasive and do not depend on the investigator’s skill level. On the other hand, their drawback is that many aspects of eDNA itself in the environment remain not completely understood, leading to significant uncertainty about quantification.

Given the population dynamics of a target organism, its eDNA dynamics at least involve shedding from bodies (Klymus et al., 2015), transport in environments (Liu et al., 2026), and biological decay (Sassoubre et al., 2016). Each elementary process has been investigated separately, and the dependence on body size and biomass (Maruyama et al., 2014; Yates et al., 2021) and environmental conditions, such as temperature (Andruszkiewicz Allan et al., 2021), flow velocity (Curtis et al., 2021), and rainfall (Reves et al., 2026), has been investigated; however, in contrast to physical phenomena governed by clear laws, as found in the cited studies above, eDNA dynamics are characterized by significant uncertainty in each elementary process, and the relationships between these processes also remain not understood well. In addition, it has been suggested that DNA data obtained from the field can exhibit significant spatiotemporal fluctuations (e.g., Augustine et al., 2026a; Carraro et al., 2023; Hervé et al., 2022; Shelton et al., 2022). Given these points, it is considered necessary to employ a model that can represent spatiotemporal fluctuations in eDNA concentrations as well as to account for uncertainties in the structure of the model.

This paper focuses on eDNA dynamics in aquatic environments, for which a relatively large number of studies exist (e.g., Brantschen et al., 2024; Broman et al., 2025; Mächler et al., 2019), specifically within river networks, which are highly familiar to humans. There is not yet a substantial body of research, as will be discussed later, on the mathematical modeling of eDNA dynamics in river networks, particularly regarding aspects such as stochastic fluctuations and the relationship with dynamic observation systems.

### 1.1.2 Superprocesses

It seems natural to employ stochastic partial differential equations (SPDEs) when describing phenomena that exhibit significant spatiotemporal variation, such as eDNA concentrations. By relying on superprocesses, which are measure-valued stochastic processes, one can consistently handle solutions with varying degrees of regularity, ranging from functions to measures.

Central examples of superprocesses include super-Brownian motion and its related models whose mathematical properties, such as the existence and uniqueness of solutions and their regularities, have been studied in detail (Etheridge, 2000; Xiong, 2013a). Computational approaches toward quantifying the spatiotemporal fluctuations of superprocesses and their scaling structures have been addressed in the fields of physics, genetics, and microbial biology (Dornic et al., 2005; Weissmann et al., 2018). More recent research trends include the study of the dynamics of interacting multispecies populations (Ji et al., 2023), as well as the modeling of hybrid superprocesses that integrate discrete and continuous elements (Forien and Wiederhold, 2025; Louvet and Wiederhold, 2026).

While there are a large number of studies on superprocesses in Euclidean spaces, there are less studies concerning cases with specialized spatial structures, such as those found in network domains. One such rare example is studies that address super-Brownian motions on metric graphs (Chapter 4 in Yang (2025)) and discrete approximations of Wright-Fisher SPDEs in a network setting (Fan, 2021). To the best of the author’s knowledge, there are no examples that address real-world phenomena. Nevertheless, there remains a significant scope for research into the real-world manifestations of superprocesses, e.g., their application to eDNA dynamics in river networks.

### 1.1.3 Observation system

Errors in its observation system are also a crucial factor that influences the analysis results of eDNA. For example, qPCR (quantitative polymerase chain reaction) is frequently used in actual investigations, and its error characteristics have been studied from a theoretical perspective. In the PCR method, the number of DNA molecules in a sample is made detectable through multiple (e.g., several dozen) rounds of amplification, after which the DNA concentration (expressed in units such as copies/mL) is calculated. The overall process can be understood as certain branching processes (Jagers and Klebaner, 2003; Sagitov and Ståhlberg, 2023).

Furlan et al. (2016) formalized an integrated statistical model to find how errors arise and propagate through measurement, PCR replication, and final quantification, demonstrating that the law of small numbers and certain composite conditional probabilities are key for understanding the PCR method. A similar statistical framework was later proposed along with a protocol to more thoroughly investigate the overall detection sensitivity of PCR (Song et al., 2020). A probabilistic framework for estimating aquatic species density from eDNA concentration data at multiple sites has also been discussed (Chambert et al., 2018). There are also studies that have examined eDNA measurement and modeling based on the eDNA Integrating Transport and Hydrology (eDITH) model (Carraro et al., 2017), e.g., Carraro et al. (2021) for the optimization of sampling strategies, Lambert and Ellner (2025) for coupling with species distribution models, and Augustine et al. (2025) for eDNA detection and quantification for low-concentration cases. Recently, Augustine et al. (2026b) evaluated the temporal variation in eDNA concentrations associated with short-term fluctuations in river. They pointed out that extracting short-term (minutes to hourly scales) fluctuations in eDNA concentration from an observation system is difficult; furthermore, their research findings suggest that the fluctuations inherent in eDNA dynamics over a long period (monthly scales) can be approximated as temporally white.

Existing studies, including those reviewed above, have focused on eDNA analysis under static (e.g., stationary) conditions, and there is a notable lack of research addressing dynamic scenarios, such as the upstream migration phenomena of fish populations. In particular, there is little knowledge regarding mathematical modeling for dynamic observations.

### 1.1.4 Model uncertainties

In general, every mathematical model is a product of the idealization of real-world phenomena. Additionally, even if the model itself is correct, it is not always possible to achieve precise model identification due to factors such as errors present in the data. Therefore, analyzing and quantifying uncertainties in a model is important for assessing its performance and interpreting the results obtained through it.

For affine processes, including superprocesses as infinite-dimensional cases, the Hansen–Sargent (HS) formalism for robust control (Hansen and Sargent, 2001) is consistent with the model structure and convenient for analysis. More specifically, the HS framework is essentially based on Laplace functionals and hence inherits the affine structure of the model, where model uncertainties are represented as distorted drift coefficients whose functional forms are determined by considering the expected difference between the identified and true models in terms of relative entropy. Due to its analytical tractability, the HS framework has been applied to a variety of problems, such as wealth and consumption dynamics (Chang et al., 2026; Pohl et al., 2024) and insurance and pension dynamics as multiplayer games (Wang and Zhang, 2024; Zhu and Zhang, 2025). In the context of eDNA, Yoshioka et al. (2026) applied the HS framework to a single river reach with a randomized flow velocity having long memory and examined how the randomness of the flow affects the ensemble statistics of eDNA; however, they neither addressed problems on river networks nor considered observation systems. In this study, the flow velocity is given as a deterministic function of time, and the focus is on the network structure and the observation system.

## 1.2 Aim and contribution

To address the research gaps (SPDE on river networks, observation systems, and model uncertainties), this paper aims at the proposal, theoretical investigation, and application of an SPDE model in a network domain accounting for observation systems and model uncertainties. Our contributions are described below.

### 1.2.1 SPDE on network

Our SPDE model is based on that proposed in Yoshioka (2026a), where the eDNA dynamics are driven by longitudinal transport along river reaches, spatiotemporal shedding and temporal decay, and spatiotemporal fluctuation by a multiplicative noise term. We focus on a tree-like network that is ubiquitous in the real world (e.g., Ballesteros and Garro, 2022; De Bartolo et al., 2025). The noise term is proportional to the square-root of the eDNA concentration, with which Laplace functionals associated with the proposed model are derived in a (semi)closed form, which is the most useful aspect shared by affine processes (Etheridge, 2000; Xiong, 2013a; Duffie et al., 2003; Schmidt et al., 2020). Networked stochastic differential equations (SDEs) as a discretization of SPDEs have also been investigated in Hening and Sabharwal (2026). Biologically, eDNA is released and degraded in the form of parcels such as cells and tissue fragments, each of which contains many DNA copies. The square-root noise represents the fluctuations arising from the generation and loss of eDNA at the level of these parcels, which yields a variance proportional to the mean, i.e., overdispersion relative to a Poisson distribution.

We address the well-posedness, i.e., the unique existence of solutions to the novel SPDE on network in a weak sense through martingale problems. Moreover, different from the previous study (Yoshioka, 2026a), we also address the pathwise uniqueness of solutions to the SPDE. We show that pathwise uniqueness is established if white noise is defined through a distribution-based approach (Xiong, 2013b) by utilizing the network structure. A key here is the use of a Lagrangian coordinate coming from the advection term of the SPDE.

As our focus is on eDNA dynamics and the observation system, we aim to keep the modeling of biological population dynamics as simple as possible, which is why we employ this relatively simple model. If one is interested in refining models of population dynamics, one approach is to utilize systems of nonlinear partial differential equations defined on a network (Nguyen et al., 2026; Yan and Chen, 2025); however, note that such an approach may lose the affine property.

SPDEs on networks have been studied in the context of incompressible flows (Cui and Sheng, 2026), the model for pattern generation (Kovács and Sikolya, 2021a), stochastic reaction-diffusion equations (Kovács and Sikolya, 2021b), and certain superprocesses (Fan, 2021; Yang, 2025); however, the SPDE in the proposed form that is seen as the advection-decay equation having non-Lipschitz multiplicative noise has not been studied thus far. Moreover, SPDEs on networks have not been extensively studied in view of applied problems.

### 1.2.2 Observation system

We couple the SPDE model on the network with an observation model analogous to that studied in Furlan et al. (2016), with an adaptation to our application. We focus on the regime where the number of PCR cycles is considered sufficiently large (Jagers and Klebaner, 2003). We account for errors in Poisson thinning and observation errors during the fitting procedure to the calibration curve. The model for the observation system is not new by itself, while we explicitly relate it with the HS framework for model uncertainties, which is a new contribution to the literature.

### 1.2.3 Model uncertainties

We apply the HS framework (Hansen and Sargent, 2001) of model uncertainties to the SPDE on a network; this in itself is a novel problem and a new application of the HS framework. We evaluate the magnitude of uncertainty using relative entropy and then address the problem of estimating the worst-case upper- and lower-bounds of the spatially averaged eDNA concentration. While a similar attempt has been made for one-dimensional river reaches, this study incorporates entirely new elements: the spatial structure of a network and the relationship between this structure and the errors that arise within an observation system.

Technically, the HS framework reduces to finding a proper solution to a Hamilton–Jacobi–Bellman (HJB) equation, which in this paper is a PDE in infinite dimensions (Ocello, 2025). We show that the HJB equation leads to the optimal solution that gives the worst-case estimation under certain conditions depending on the network structure and the level of uncertainties. Moreover, the solution can be obtained in a closed form and can be implemented in applied problems without resorting to time-consuming numerical methods such as Monte Carlo techniques. Another advantage of this approach is that the worst-case models can be expressed through Laplace functionals, and hence, the tractability due to employing superprocesses is not lost. We explore an application that leverages this high level of analyzability.

#### 1.2.4 Application case study

We address an application of the proposed model to a midstream part of a Class-A river network in Japan, which consists of three river reaches with one confluence point. We have weekly eDNA observation data for the migratory fish *Plecoglossus altivelis altivelis* (Ayu) (Tsukamoto and Uchida, 1992) in each river reach, and this configuration is the simplest network structure. We used a qPCR method to obtain the data. We perform a sensitivity analysis of the proposed SPDE model and quantify how uncertainties propagate through the model within the HS framework.

### 1.3 Structure of this paper

In **Section 2**, we define a network domain and formulate the superprocess model governing eDNA dynamics and its observation system. In **Section 3**, we mathematically analyze this model. In **Section 4**, we apply the model to a fish migration problem along with observed eDNA data. In **Section 5**, we summarize the results obtained and present future perspectives of this study. **Appendix** contains proofs of **Propositions**, auxiliary results, and supplementary data.

## 2. Mathematical model

### 2.1 Network domain and notation

Throughout this paper, we work on a complete filtered probability space $\left(\Omega, \mathcal{F}, \left(\mathcal{F}_t\right)_{t \geq 0}, \mathbb{P}\right)$ as usual in stochastic calculus (e.g., Chapter 3 in Karatzas and Shreve (1991)). The expectation is denoted by $\mathbb{E}$.

The network domain we consider has a tree structure with a finite number of edges (**Fig. 1**). The bottom of the tree structure corresponds to the downstream-end of a river network (outlet), and the terminal reaches its upstream-ends. Each edge corresponds to a river reach and is identified with a compact interval, and we assume that there exists exactly one most downstream edge called $E_1$ (called the level 1 edge). To consider nontrivial network structures, we assume that there are $n \geq 2$ edges $\left\{E_{2,j}\right\}_{j=1,2,3,\ldots,n}$ (called level 2 edges) that are connected to the upstream-end of $E_1$ through a node. We can recursively consider higher-level edges that are connected to the level 2 edges, e.g., the level 3 edges connected to the upstream-end of the $j$ th level 2 edge $E_{2,j}$ are denoted by $\left\{E_{2,j,k}\right\}_{k=1,2,3,\ldots,}$. The network domain constructed in this way, which contains a finite number of edges, is denoted by $\mathbb{X}$. Note that $\mathbb{X}$ does not contain nodes but only edges and can therefore be considered as a collection of edges encoded with their connection information. We also set $\bar{\mathbb{X}}$ as $\mathbb{X}$ complemented by nodes.

There are no less than 3 edges in the network $\mathbb{X}$ and the $i$ th edge (the numbering is not important here, except for the level 1 edge) is identified with an interval $\Omega_i = [0, L_i]$, along which the one-dimensional abscissa $x_i \in \Omega_i$ is defined, where $x_i = 0$ and $x_i = L_i$ correspond to the downstream-end and upstream-end of the edge, respectively. The level 1 edge is thus identified with $\Omega_1 = [0, L_1]$, and the outlet is $x_1 = 0$.

The collection of all functions $\phi : \mathbb{X} \to \mathbb{R}$ that are bounded and continuous is denoted by $C_{b,\mathbb{X}}$, where the continuity here implies that, at each node, the values of $\phi$ coincide among all the edges that share it. For example, the continuity condition at the node shared by the level 1 edge and level 2 edges is expressed as $\phi_1(L_1 - 0) = \phi_{2,j}(+0)$ ($j = 1,2,3,...n$). The collection of all functions $\phi : \mathbb{X} \to \mathbb{R}$ that are bounded and continuous and continuously differentiable arbitrary times in each edge is denoted by $C_{\mathbb{X}}^{\infty}$. We set $C_{b,\mathbb{X}}^{\infty} = C_{b,\mathbb{X}} \bigcap C_{\mathbb{X}}^{\infty}$. The collection of all nonnegative finite measures on $\mathbb{X}$ is denoted by $\mathcal{M}_+$. For each fixed $T > 0$, $\mathbb{D}([0,T], \mathcal{M}_+)$ represents the collection of all time-dependent, càdlàg (right-continuous with left limits) nonnegative finite measures equipped with Skorohod topology. Nonnegative finite measures on $\overline{\mathbb{X}}$ are denoted by $\mathcal{M}_+(\overline{\mathbb{X}})$.

We fix an arbitrary $T > 0$ in the rest of **Sections 2-3**. We may omit subscripts and/or arguments in variables if there is no confusion. The subscript “$t$” represents quantity at time $t$, and the subscript $i$ represents quantity defined on $\Omega_i$. We say “on $\mathbb{X}$” if some statement or equation holds true for all $x_i \in \Omega_i$ for all $i$ of $\mathbb{X}$.

***Remark 1.*** In cases where the coefficients of an SPDE vary spatially in a piecewise constant manner, the problem can be reduced to the case where multiple edges are connected in series.

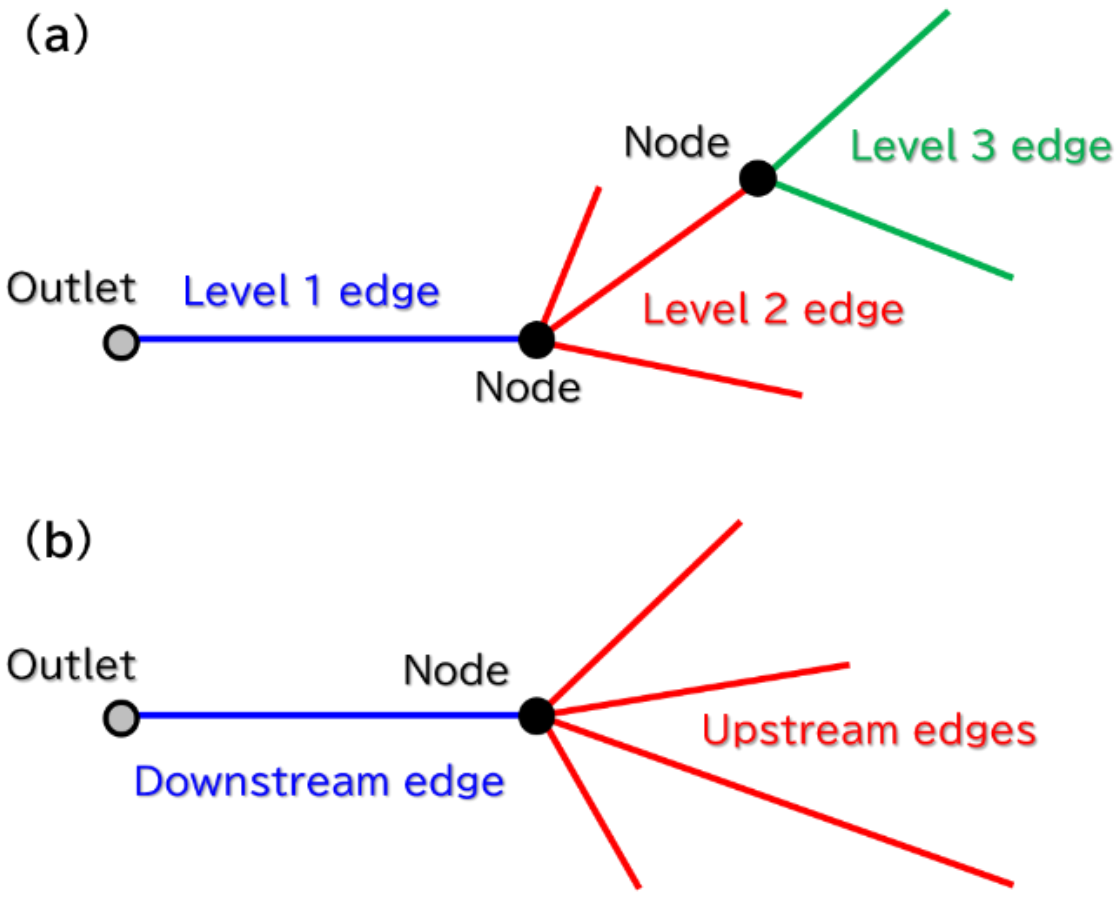

**Fig. 1** A conceptual diagram of networks: (a) a network domain with one level 1 edge, three level 2 edges, and two level 3 edges; (b) a network theoretically studied in **Sections 2-4**

## 2.2 SPDE model

The eDNA mass per unit reach length (copies $m^2$/mL) of a target species at time $t$ and $x_i \in \Omega_i$ is denoted by $X_{i,t}(x_i)$. For modeling simplicity, we assume that each river reach has a spatially constant cross-sectional area $A_{i,t} > 0$. The eDNA concentration $C_{i,t}(x_i)$ is recovered as $C_{i,t}(x_i) = X_{i,t}(x_i) / A_{i,t}$.

We consider the SPDE model for a generic source term here, and a model with a specific source term will be discussed in **Section 4**. Our SPDE model reads

$$\frac{\partial X_{i,t}(x_i)}{\partial t} = \underbrace{u_{i,t} \frac{\partial X_{i,t}(x_i)}{\partial x_i}}_{\text{Advection}} - \underbrace{R_{i,t} X_{i,t}(x_i)}_{\text{Decay}} + \underbrace{f_{i,t}(x_i)}_{\text{Source}} + \underbrace{\sigma_{i,t} \sqrt{X_{i,t}(x_i)} \dot{W}_{i,t}}_{\text{Noise}} \quad \text{for } t > 0 \text{ on } \mathbb{X} \tag{1}$$

subject to an initial condition $X_{\cdot,0}$ and proper boundary and internal boundary conditions. Here, $u_{i,t} > 0$ is the flow velocity of river water where the flow direction is toward smaller $x_i$, $R_{i,t} > 0$ is the decay rate of eDNA, $f_{i,t}(x) \geq 0$ is the shedding rate of eDNA from the population of target species, $\dot{W}_{i,t}$ is space-time white noise (Definition 1.3.1 in Dalang and Sanz-Solé (2026)) that is independent among different edges, and $\sigma_{i,t} \geq 0$ is the noise intensity.

We must specify boundary and internal boundary conditions to completely describe the fate of eDNA on $\mathbb{X}$. The level 1 edge $\Omega_1$ represents the most downstream river reach, and the free-outflow condition of eDNA is specified at the outlet, meaning that no explicit boundary condition is specified at $x_1 = 0$. Because there is no transport of eDNA further upstream from the upstream-ends of the river network, the no-flux condition is specified at each upstream-end in $\mathbb{X}$, i.e., we set $X_{i,t}(L_i) = 0$ if the $i$ th edge is an upstream-end of $\mathbb{X}$.

We also need an internal boundary condition to be satisfied at each node. By assuming that each node purely conveys water and eDNA from upstream to downstream, we formally impose the following internal boundary conditions commonly employed in hydrology and hydraulics (e.g., Aydin et al., 2022; Rosenzweig et al., 2014): for $t > 0$,

$$\underbrace{u_{i,t} X_{i,t}(L_i)}_{\text{Downstream edge}} = \underbrace{\sum_j u_{j,t} X_{j,t}(0)}_{\text{Upstream edges}} \tag{2}$$

and

$$\underset{\text{Downstream edge}}{A_{i,t} u_{i,t}} = \underbrace{\sum_j A_{j,t} u_{j,t}}_{\text{Upstream edges}}. \tag{3}$$

The left-hand sides of (2) and (3) correspond to the $i$ th edge and their right-hand sides to the upstream edges of the $i$ th edge, which is here numbered through the index $j$. The condition (2) means the conservation of eDNA mass and complete mixing of eDNA at the node. The condition (3) represents the conservation of water mass at the node.

In (1), the advection term means that eDNA parcels are transported downstream along a given water flow, and the spatial dispersion can be accounted for by randomizing the flow velocity $u$ (Yoshioka et al., 2026). The decay term is assumed to be proportional to the eDNA concentration based on the experimental findings that the speed of decay is exponential in time (e.g., McKnight et al., 2024; Sedlmayr and Schenekar, 2024). The source term is independent from the dynamics of eDNA and is linked to the population dynamics of the target species. The noise term represents spatiotemporal fluctuation in eDNA dynamics, and the solution-dependent form guarantees that solutions to the SPDE remain nonnegative, which is a natural requirement. This term allows for the derivation of closed-form Laplace functionals; however, this term introduces a non-Lipschitz solution-dependent coefficient into the model, which makes its mathematical analysis more difficult.

***Remark 2.*** If there is no network structure (the domain is a one-dimensional interval) and the cross-sectional area $A$ is a constant, then this model reduces to the previous one (Yoshioka, 2026a). Moreover, at the scale of our application, where the travel time of water through each river reach is of the order of hours, longitudinal transport is dominated by advection rather than by dispersion, and adding a second-order partial differential term would break the Lagrangian structure used in **Proposition 2**.

## 2.3 Observation system

In this paper, we discuss that the qPCR-based observation system can be effectively linked to the HS framework. We assume that water samples are collected at $n_l$ locations $P_l \in \mathbb{X}$ ($l = 1, 2, \ldots, n_l$) and at $n_m$ time instances $t_m$ ($m = 1, 2, \ldots, n_m$), giving $n_l n_m$ samples in total. The sample collected at $P_l$ and $t_m$ is denoted by $S_{l,m}$. Each sample is analyzed by qPCR with $n_o$ replicate wells, and the wells are distributed over plates, where $p(l,m)$ denotes the plate on which the wells of $S_{l,m}$ are analyzed. The observation system consists of the following five steps **A-E**.

**A. Sampling.** Because solutions to the SPDE (1) are measure-valued, the concentration at a point is not necessarily well-defined. We therefore define the eDNA concentration in $S_{l,m}$ as the spatial average

$$C_{l,m} = \frac{1}{A_{l,m}} \int_{\mathbb{X}} \rho_l(x) X_{t_m}(\mathrm{d}x). \tag{4}$$

Here, $\rho_l$ is a bounded and nonnegative function concentrated around $P_l$ with a unit integral with a support not containing boundaries of the edges, $A_{l,m} = A_{i_l,t_m}$ is the cross-sectional area at $P_l$ with $i_l$ being the edge number in which $P_l$ is located, and the value of $C_{l,m}$ is unknown to the observer.

**B. Filtration, extraction, and well preparation.** The number of eDNA copies $N_{l,m}^{(o)}$ in the $o$ th well ($o = 1, 2, \ldots, n_o$) of $S_{l,m}$ follows, conditionally on $\lambda_{l,m}$ and $C_{l,m}$, the Poisson distribution with intensity $\lambda_{l,m} C_{l,m}$ (e.g., Furlan et al., 2016; Song et al., 2020). The coefficient $\lambda_{l,m} > 0$ is the product of the filtered volume, the recovery rate during filtration and extraction, the survival probability of eDNA between sampling and filtration, and the fraction of the extract used as the template in each well. It is a random variable specific to each sample but common to its $n_o$ wells. Conditionally on $\lambda_{l,m}$ and $C_{l,m}$, the $n_o$ wells are independent and identically distributed.

**C. Amplification and measurement.** In each well, the eDNA copies are amplified, and the cycle threshold (called Ct) is obtained as follows if $N_{l,m}^{(o)} > 0$:

$$\mathrm{Ct}_{l,m}^{(o)} = a_p - s_p \log_{10} N_{l,m}^{(o)} + \epsilon_{l,m}^{(o)}, \quad p = p(l,m), \tag{5}$$

where $a_p \in \mathbb{R}$ and $s_p > 0$ are the true amplification characteristics of plate $p$ and $\epsilon_{l,m}^{(o)}$ is a well-specific noise. This relationship follows from the branching-process description of PCR in the regime where the number of copies is sufficiently large (Jagers and Klebaner, 2003). When $N_{l,m}^{(o)}$ is small, additional fluctuations arise from the early cycles of amplification, and when $N_{l,m}^{(o)} = 0$, no Ct value is obtained (called No Ct).

**D. Standard series.** For each plate $p$, a calibration curve $(\hat{a}_p, \hat{s}_p)$ is estimated from a standard series measured on the same plate, where the concentrations of the standard series are expressed in units of a nominal concentration. Here, the standard series is a set of samples of a target DNA fragment prepared by serial dilution (typically tenfold) from a stock of known concentration; it is analyzed on the same plate as the water samples, and the calibration curve $(\hat{a}_p, \hat{s}_p)$ is obtained by fitting the relationship between the Ct values and the logarithm of the concentrations of the standard series.

**E. Conversion.** The reported concentration of each well is calculated as follows:

$$\hat{C}_{l,m}^{(o)} = \frac{\tilde{\kappa}_p}{\overline{\lambda}} 10^{\frac{\hat{a}_p - \mathrm{Ct}_{l,m}^{(o)}}{\hat{s}_p}}, \quad p = p(l,m), \tag{6}$$

where $\overline{\lambda}$ is the nominal value of $\lambda_{l,m}$ (e.g., computed from the filtered volume and template fraction without correcting for the recovery rate) and $\tilde{\kappa}_p$ is the number of copies per unit nominal concentration assigned to the standard by the analyst. We denote the true number of copies per unit nominal concentration by $\kappa_p$, which may differ from $\tilde{\kappa}_p$. Each standard of nominal concentration $C$ contains $N = \kappa_p C$ copies per well. Substituting this into (5) gives $\mathrm{Ct} = (a_p - s_p \log_{10} \kappa_p) - s_p \log_{10} C + \epsilon$ which is linear in $\log_{10} C$. Therefore, when the calibration curve is fitted to the pairs of $\log_{10} C$ and Ct of the standard series, its intercept $\hat{a}_p$ estimates $a_p - s_p \log_{10} \kappa_p$, not $a_p$ itself. Assuming $\hat{s}_p = s_p$ for simplicity and substituting (5) into (6), we obtain

$$\hat{C}_{l,m}^{(o)} = \frac{N_{l,m}^{(o)}}{\overline{\lambda}} 10^{\eta_p} 10^{-\epsilon_{l,m}^{(o)}/s_p} \tag{7}$$

with

$$\eta_p = \log_{10}\left(\frac{\tilde{\kappa}_p}{\kappa_p}\right) + \frac{\hat{a}_p - \left(a_p - s_p \log_{10} \kappa_p\right)}{s_p}, \tag{8}$$

which is common to all wells on the plate $p$. The first term on the right-hand side of (8) is the error in the assigned copy number of the standard, and the second term is the estimation error of the intercept.

In summary, the observation errors have three layers: the sample level ($\lambda_{l,m}$), the well level (the Poisson thinning and $\epsilon_{l,m}^{(o)}$), and the plate level $\eta_p$. Because the Laplace functional of $N$ (given $C$) is exponentially affine in $C$, the model remains consistent with the affine structure of the SPDE (1) up to the Poisson layer, with the remaining error entering multiplicatively thereafter. The integral formulation (4) for sampling is justified considering that actual sampling in a river does not happen in an instant; rather, the sampling of water takes a certain amount of time, probably ranging from tens of seconds to several minutes. In other words, throughout this process, the water being sampled continues to flow downstream from the upstream side. This implies that the weight function $\rho_l$ can be chosen to have a positive width. For example, if the sampling duration is $\zeta_m$, then the length of the water segment passing through during this interval is approximately $\zeta_m u_{i_l,t_m}$, and the support of $\rho_l$ can have a length of this order.

Finally, not all components of the observation system can be identified from the observed data. Because $\kappa_p$ and $a_p$ shift the Ct values of the standard series in the same way, the two terms in (8) cannot be estimated separately except through the Poisson behavior at low copy numbers; therefore, we treat $\eta_p$ as a single plate effect. The identifiability issue is discussed in **Section 3**.

## 3. Mathematical analysis

### 3.1 Preliminaries

We mathematically analyze the SPDE (1). We also extend the model to account for uncertainties in the HS framework. This section focuses on star-shaped networks with one downstream edge $E_1\left(=\Omega_1\right)$ and multiple upstream edges $\left\{E_{2,j}\right\}_{j=1,2,\ldots,n}\left(=\left\{\Omega_i\right\}_{i=2,3,\ldots,n+1}\right)$ with $n \geq 2$, while the results obtained can be extended to cases with higher levels (**Remark 3**).

We mainly study weak solutions to the SPDE (1) based on martingale problems. Here, a measure version of $X_{i,t}\left(x_i\right)$ is denoted by $X_{i,t}\left(\mathrm{d}x_i\right)$ with an abuse of notations. To simplify notation, we introduce the following: for any $\phi: \mathbb{X} \to \mathbb{R}$, $X \in \mathbb{D}\left([0,T], \mathcal{M}_+\right)$, and a generic coefficient $q_{i,t}\left(x_i\right)$ attributed to each edge,

$$\left\langle q_t \phi, X_t \right\rangle := \sum_{i=1}^{n+1} \int_0^{L_i} q_{i,t}\left(x_i\right) \phi\left(x_i\right) X_t\left(\mathrm{d}x_i\right) \text{ and } \left\langle q_t \frac{\partial \phi}{\partial x}, X_t \right\rangle := \sum_{i=1}^{n+1} \int_0^{L_i} q_{i,t}\left(x_i\right) \frac{\mathrm{d}\phi\left(x_i\right)}{\mathrm{d}x_i} X_t\left(\mathrm{d}x_i\right). \tag{9}$$

We also write

$$\langle q_t \phi, \mathrm{d}x \rangle = \sum_{i=1}^{n+1} \int_0^{L_i} q_{i,t}(x_i)\phi(x_i)\mathrm{d}x_i . \tag{10}$$

Now, we define weak solutions to the SPDE (1).

***Definition 1***

*A couple* $(X, \mathbb{F})$ *of a time-dependent measure* $X \in \mathbb{D}([0,T], \mathcal{M}_+)$ *and a càdlàg and nondecreasing adapted process* $\mathbb{F}:[0,T] \to [0,+\infty)$ *with* $\mathbb{F}_0 = 0$ *is said to be a weak solution if, for any* $\phi \in C_{b,\mathbb{X}}^{\infty}$,

$$\begin{aligned} M_t(\phi) &:= \langle \phi, X_t \rangle - \langle \phi, X_0 \rangle \\ &+ \phi_1(0)\mathbb{F}_t + \int_0^t \left\langle u_s \frac{\partial \phi}{\partial x}, X_s \right\rangle \mathrm{d}s + \int_0^t \langle R_s \phi, X_s \rangle \mathrm{d}s - \int_0^t \langle f_s \phi, \mathrm{d}x \rangle \mathrm{d}s \end{aligned} \quad \textit{for } t \in [0,T] \tag{11}$$

*is a martingale whose quadratic variation* $\langle\langle M(\phi) \rangle\rangle_t$ *is given by*

$$\langle\langle M(\phi) \rangle\rangle_t = \int_0^t \langle \sigma_s^2 \phi^2, X_s \rangle \mathrm{d}s \ \textit{ for } \ t \in [0,T]. \tag{12}$$

For measures on $\bar{\mathbb{X}}$, the integral in (9) is understood as the integral over $\bar{\mathbb{X}}$ where each node is counted only once. The values of the edgewise coefficients $u$, $R$, and $\sigma$ at the nodes are immaterial since $\int_0^T X_s(\{\text{nodes}\})\mathrm{d}s = 0$ for the solution constructed in **Appendix A** and hence for any weak solutions by the uniqueness in law.

The weak formulation (11)-(12) is obtained by formally multiplying the SPDE (1) by $\phi$ and then taking integration by parts, along with the continuity of $\phi$ at the node, the boundary conditions, and the internal boundary condition (2). Terms related to internal boundary conditions do not arise in (11)-(12), while only the boundary term proportional to $\phi_1(0)$ remains, which plays the role of the outflow flux of the eDNA mass. We have the “formal” expression $\mathbb{F}_t = \int_0^t u_{1,s} X_s(0)\mathrm{d}s$; however, this formulation is valid only if $X$ admits a density continuous at $x_1 = 0$.

Throughout **Section 3**, we impose the following assumption to guarantee the existence of weak solutions to the SPDE (1). These assumptions are considered not restrictive in applications because distributing coefficients in each reach is a common approach (e.g., Lambert and Ellner, 2025); particularly, $X_0 \equiv 0$ in our case study.

***Assumption 1***

*The coefficients* $u$, $R$, *and* $\sigma$ *are constant in each edge and are bounded, positive, and continuous in time. The coefficient* $f$ *is bounded, nonnegative, continuous in time, and continuous in each edge. The initial condition* $X_0 \in \mathcal{M}_+$ *has no atoms and satisfies* $\langle 1, X_0 \rangle < +\infty$.

***Remark 3.*** All **Propositions** presented in **Section 3** carry over to the cases where edges with higher levels exist. Indeed, the Laplace functional is computed from downstream to upstream, while solutions are constructed from upstream to downstream. These procedures can be implemented inductively.

## 3.2 Generic model

### 3.2.1 Weak solution

This subsection presents two propositions. The first proposition concerns the unique existence of weak solutions along with the formula for the Laplace functional. We set $z_{i,t,T} = \int_t^T u_{i,s} \mathrm{d}s$. Additionally, if $x_i \in (0, z_{i,t,T})$, we set $\theta = \theta_{i,t,T} \in (t,T)$ as the unique solution to the implicit equation $x_i = z_{i,t,\theta}$.

***Proposition 1***

***(a) Well-posedness:*** *the SPDE (1) admits a unique weak solution.*

***(b) Laplace functional:*** *for each nonnegative* $\phi \in C_{b,\mathbb{X}}^{\infty}$ *and* $t \in [0,T]$*, the following formula holds true:*

$$\mathbb{E}\left[\exp\left(-\langle \phi, X_T \rangle\right) \middle| \mathcal{F}_t\right] = \exp\left(-\mu_t - \langle \vartheta_t, X_t \rangle\right) \tag{13}$$

*with*

$$\mu_t = \int_t^T \langle f_s \vartheta_s, \mathrm{d}x \rangle \mathrm{d}s, \tag{14}$$

$$\vartheta_{1,t}(x_1) = \begin{cases} 0 & (x_1 \le z_{1,t,T}) \\ \phi_1(x_1 - z_{1,t,T}) e^{-\int_t^T R_{1,s} \mathrm{d}s} \left(1 + \phi_1(x_1 - z_{1,t,T}) \int_t^T \frac{\sigma_{1,s}^2}{2} e^{-\int_s^T R_{1,v} \mathrm{d}v} \mathrm{d}s\right)^{-1} & (x_1 > z_{1,t,T}) \end{cases}, \tag{15}$$

*and*

$$\vartheta_{i,t}(x_i) = \begin{cases} \vartheta_{1,\theta_{i,t,T}}(L_1) e^{-\int_t^{\theta_{i,t,T}} R_{i,s} \mathrm{d}s} \left(1 + \vartheta_{1,\theta_{i,t,T}}(L_1) \int_t^{\theta_{i,t,T}} \frac{\sigma_{i,s}^2}{2} e^{-\int_s^{\theta_{i,t,T}} R_{i,v} \mathrm{d}v} \mathrm{d}s\right)^{-1} & (x_i \le z_{i,t,T}) \\ \phi_i(x_i - z_{i,t,T}) e^{-\int_t^T R_{i,s} \mathrm{d}s} \left(1 + \phi_i(x_i - z_{i,t,T}) \int_t^T \frac{\sigma_{i,s}^2}{2} e^{-\int_s^T R_{i,v} \mathrm{d}v} \mathrm{d}s\right)^{-1} & (x_i > z_{i,t,T}) \end{cases}. \tag{16}$$

*Both* $\mu$ *and* $\vartheta$ *are nonnegative. Additionally, (13) holds true for bounded nonnegative Borel* $\phi$.

We prove **Proposition 1(a)** by finite-dimensional approximation together with **Proposition 2** and **Proposition 1(b)** by approximating the SPDE through affine diffusions.

### 3.2.2 Pathwise solution

The second proposition concerns the pathwise uniqueness of weak solutions to the SPDE (1) on a Lagrangian coordinate moving with water parcels flowing down along $\mathbb{X}$. We introduce the transformation of variables $(t, x_i) \to (t, x_i + U_{i,t})$ with $U_{i,t} = \int_0^t u_{i,s} \mathrm{d}s$. We consider this transformation in view of the flow of eDNA parcels (the subscript $i$ is omitted in this paragraph for simplicity). For each $y \in [0, L + U_T]$, we set $s_y = U^{-1}\left(\max\{y - L, 0\}\right)$ and $\tau_y = U^{-1}(y)$ ($U^{-1}$ is the inverse of $U$). For each label $y \in [0, L + U_T]$, the corresponding water parcel is located at $x = y - U_t$ at time $t$ and stays in the edge during time interval $[s_y, \tau_y] \cap [0, T]$. Parcels with $y > L$ enter the edge through its upstream-end at time $s_y$. If the edge is the most upstream edge, they carry zero mass because of $X_t(L) = 0$; otherwise, they carry the mass transported from the upstream edges through the node.

We introduce auxiliary SDEs. For each edge $\Omega_i$, we set

$$\Psi_{i,t}(y_i) = \int_{y_i - U_{i,t}}^{L_i} X_{i,t}(\mathrm{d}x_i), \quad t \in [s_{i,y}, \tau_{i,y}] \cap [0, T], \tag{17}$$

which is the total mass of eDNA contained in $y_i - U_{i,t} \le x_i \le L_i$ in the edge at time $t$. Let $W_i(\mathrm{d}t, \mathrm{d}a)$ be space-time white noise on $[0, T] \times [0, +\infty)$ that is independent among different edges, where the second variable $a$ represents a level of the cumulative mass rather than a spatial position (Xiong, 2013b). For the upstream edges ($\Omega_i$, $i \ge 2$), by (1), we can formally derive the SDE of $\Psi_{i,t}(y_i)$ as follows:

$$\mathrm{d}\Psi_{i,t}(y_i) = \left( \int_{y_i - U_{i,t}}^{L_i} f_{i,t}(x_i)\mathrm{d}x_i - R_{i,t}\Psi_{i,t}(y_i) \right)\mathrm{d}t + \sigma_{i,t} \int_0^{\Psi_{i,t-}(y_i)} W_i(\mathrm{d}t, \mathrm{d}a), \quad t \in (s_{i,y}, \tau_{i,y}] \cap (0, T] \tag{18}$$

subject to the initial condition $\Psi_{i,s_{i,y}}(y_i) = X_0([y_i, L_i])$ if $y_i \le L_i$ and $\Psi_{i,s_{i,y}}(y_i) = 0$ otherwise.

For the downstream edge $\Omega_1$, let $F_t$ be the cumulative mass of eDNA that has flowed into the edge through its upstream-end by time $t$, which is the sum of the cumulative outflows from the upstream edges connected to the node. Then, again by (1), we formally derive the SDE of $\Psi_{1,t}(y_1)$ as follows:

$$\mathrm{d}\Psi_{1,t}(y_1) = \left( \int_{y_1 - U_{1,t}}^{L_1} f_{1,t}(x_1)\mathrm{d}x_1 - R_{1,t}\Psi_{1,t}(y_1) \right)\mathrm{d}t + \mathrm{d}F_t + \sigma_{1,t} \int_0^{\Psi_{1,t-}(y_1)} W_1(\mathrm{d}t, \mathrm{d}a), \quad t \in (s_{1,y}, \tau_{1,y}] \cap (0, T] \tag{19}$$

subject to the initial condition $\Psi_{1,s_{1,y}}(y_1) = X_0([y_1, L_1])$ if $y_1 \le L_1$ and $\Psi_{1,s_{1,y}}(y_1) = 0$ otherwise. Here, $F_t$ is nondecreasing and càdlàg, and it is determined by the solutions on the upstream edges (**Remark 4**).

Once the pathwise uniqueness has been established on all the upstream edges, $F_t$ is common to any two solutions on the downstream edge, and the term $\mathrm{d}F_t$ cancels out when their difference is considered. For all $i$, the noise term satisfies $\mathrm{d}\left\langle\left\langle \Psi_i(y_i) \right\rangle\right\rangle_t = \sigma_{i,t}^2 \Psi_{i,t}(y_i)\mathrm{d}t$, which is consistent with the quadratic variation of the martingale problem. Moreover, for any $y_{i,1} < y_{i,2}$, the increment $\Psi_{i,t}(y_{i,1}) - \Psi_{i,t}(y_{i,2})$ is driven by $\int_{\Psi_{i,t-}(y_{i,2})}^{\Psi_{i,t-}(y_{i,1})} W_i(\mathrm{d}t, \mathrm{d}a)$ and is therefore independent of the noise $\int_0^{\Psi_{i,t-}(y_{i,2})} W_i(\mathrm{d}t, \mathrm{d}a)$ driving $\Psi_{i,t}(y_{i,2})$.

We present the pathwise uniqueness result along with the definition of weak and strong solutions to the SDEs.

***Definition 2***

*Fix an edge $\Omega_i$ and a label $y_i$. A weak solution to the SDE (18) (resp., (19)) is a pair consisting of a filtered probability space with a space-time white noise $W_i\left(\mathrm{d}t,\mathrm{d}a\right)$ (together with the inflow $F$ for (19)) and a nonnegative process $\Psi_{i,t}\left(y_i\right)$ adapted to the filtration, such that (18) (resp., (19)) holds almost surely in the integral form. The pathwise uniqueness holds true if any two weak solutions defined on the same probability space with the same white noise, the same inflow, and the same initial condition are a.s. indistinguishable. A weak solution is called a strong (pathwise) solution if it is adapted to the filtration generated by the white noise $W_i$, the inflow $F$, and the initial condition.*

***Proposition 2***

***(a)*** *For each $i=2,3,...,n+1$ and $y_i\in\left[0,L_i+U_{i,T}\right]$, the SDE (18) admits a unique strong (pathwise) solution that is continuous and nonnegative.*

***(b)*** *For each $y_1\in\left[0,L_1+U_{1,T}\right]$, the SDE (19) admits a unique strong (pathwise) solution that is càdlàg and nonnegative.*

***(c)*** *For any weak solution $\left(X,\mathbb{F}\right)$ of the SPDE (1), the process $\Psi$ defined by (17) solves the SDEs (18)-(19) with suitably constructed white noises $W_i$, and the mapping $y_i\to\Psi_{i,t}\left(y_i\right)$ is nonincreasing. Consequently, weak solutions to the SPDE (1) are unique in law.*

Note that **Proposition 2** concerns pathwise uniqueness with respect to the specific white noises indexed by $a$. It does not imply pathwise uniqueness with respect to the space-time white noise in (1), although the laws of the solutions coincide.

***Remark 4.*** The term $\mathrm{d}F_t$ in (19) is explicitly available: $\mathrm{d}F_t=\sum_{i=2}^{n}\mathrm{d}F_{i,t}$ with $\mathrm{d}F_{i,t}$ being found from

$$\mathrm{d}M_{i,t}\left(1\right)=\mathrm{d}\left\langle 1,X_t\right\rangle_i+\mathrm{d}F_{i,t}+\left\langle R_t,X_t\right\rangle_i\mathrm{d}t-\left\langle f_t,\mathrm{d}x\right\rangle_i\mathrm{d}t, \tag{20}$$

where $\mathrm{d}M_{i,t}\left(1\right)=\sigma_{i,t}\int_0^{X_{i,t-}\left(\Omega_i\right)}W_i\left(\mathrm{d}t,\mathrm{d}a\right)$ and $\left\langle\cdot,\cdot\right\rangle_i$ represents the integration on $\Omega_i$.

### 3.3 Observation system

According to **Section 2.3**, conditionally on $\lambda_{l,m}$ and $C_{l,m}$ given in (4), the copy numbers $N_{l,m}^{(o)}$ ($o=1,2,\ldots,n_o$) are independent and follow the Poisson distribution with the intensity $\lambda_{l,m}C_{l,m}$. Hence, for $q_o\geq 0$ ($o=1,2,\ldots,n_o$), we have

$$\mathbb{E}\left[\left.\exp\left(-\sum_{o=1}^{n_o} q_o N_{l,m}^{(o)}\right)\right|\lambda_{l,m}, C_{l,m}\right] = \exp\left(-\lambda_{l,m} C_{l,m}\sum_{o=1}^{n_o}\left(1-e^{-q_o}\right)\right). \tag{21}$$

Then, by (4), we have

$$\lambda_{l,m} C_{l,m}\sum_{o=1}^{n_o}\left(1-e^{-q_o}\right) = \left\langle \phi_{l,m}, X_{t_m}\right\rangle \text{ with } \phi_{l,m} = \frac{\lambda_{l,m}}{A_{l,m}}\sum_{o=1}^{n_o}\left(1-e^{-q_o}\right)\rho_l \ge 0. \tag{22}$$

Therefore, observations at several locations at the same time $t_m$ correspond to $\phi = \phi_m := \sum_{l=1}^{n_l}\phi_{l,m}$.

Observations at different times are slightly more complicated but essentially depend on the Laplace functionals. Let $0 = t_0 < t_1 < t_2 < \cdots < t_{n_m} < T$ be the observation times. We define $\vartheta_t^{(m)}$ and $\mu_t^{(m)}$ for $m = n_m, n_m-1, \ldots, 1$ recursively backward in time. With $\vartheta_t^{(n_m+1)} \equiv 0$, for each $m$, $\vartheta_t^{(m)}$ for $t \in \left[t_{m-1}, t_m\right]$ is defined as $\vartheta_t$ in (15)-(16) with the formal replacement $T \to t_m$ on the interval $\left[t_{m-1}, t_m\right]$ subject to the terminal condition $\vartheta_{t_m}^{(m)} = \phi_m + \vartheta_{t_m}^{(m+1)}$. We also set $\mu_t^{(m)} = \int_t^{t_m}\left\langle f_s\vartheta_s^{(m)}, \mathrm{d}x\right\rangle \mathrm{d}s$ for $t \in \left[t_{m-1}, t_m\right]$. For each $k = 1, 2, \ldots, n_m$ and $t \in \left[t_{k-1}, t_k\right]$, the tower property of conditional expectations yields

$$\mathbb{E}\left[\left.\exp\left(-\sum_{m=k}^{n_m}\left\langle \phi_m, X_{t_m}\right\rangle\right)\right|\mathcal{F}_t\right] = \exp\left(-\mu_t^{(k)} - \sum_{m=k+1}^{n_m}\mu_{t_{m-1}}^{(m)} - \left\langle \vartheta_t^{(k)}, X_t\right\rangle\right). \tag{23}$$

Particularly, setting $k = 1$ and $t = 0$, along with the assumption $X_0 \equiv 0$ (satisfied in our application), gives the Laplace functional of all the observations, which is stated as a proposition below.

***Proposition 3***

*Assume* $X_0 \equiv 0$. *Then, given all* $\lambda_{l,m}$, *it follows that*

$$\mathbb{E}\left[\exp\left(-\sum_{m=1}^{n_m}\left\langle \phi_m, X_{t_m}\right\rangle\right)\right] = \exp\left(-\sum_{m=1}^{n_m}\mu_{t_{m-1}}^{(m)}\right). \tag{24}$$

The right-hand side of (24) is computable using common quadrature rules (e.g., midpoint method) based on **Proposition 1**.

We close this subsection with a discussion about parameter invariance in (24). In our observation system, the two terms in (8) cannot be estimated separately because the true copy number $\kappa_p$ and the intercept $a_p$ shift the Ct values in the same way. They can be separated only through the Poisson behavior at low copy numbers, such as the frequency of No Ct in the most diluted standard, which depends on the absolute number of copies but not on the intercept. Since only a few such wells are available per plate, we treat $\eta_p$ as a single random effect estimated from the standard series. Moreover, the overall absolute scale, namely, a plate-independent component of $\tilde{\kappa}_p / \kappa_p$ together with $\lambda_{l,m} / \overline{\lambda}$, enters the mean of the observations only through its product with the shedding rate $f$ due to the form of (1). Because of the square-root noise, rescaling the solution of (1) by a constant (say $c>0$) is equivalent to multiplying the shedding rate $f$ by $c$ and the squared noise intensity $\sigma^2$ by $c$; hence, this scale is absorbed into an apparent shedding rate and an apparent noise intensity. Strictly speaking, Poisson thinning depends on the absolute number of copies and thus carries information on this scale, but this information is weak when most wells contain many copies, as in our application.

## 3.4 Model uncertainties

We address the issue of model uncertainties in the HS framework, where the size of uncertainties is measured through a relative entropy and distorted models through Girsanov transformations. We show that the analytical tractability of the worst-case models is preserved even for river networks, demonstrating its versatility. In **Section 3.4**, as in **Proposition 3**, we assume that all $\lambda_{l,m}$ are given.

### 3.4.1 Distorted model and relative entropy

We assume that the SPDE (1) is not necessarily a correct model, and there is some distortion in the drift, i.e., some term is lacking or excessive. The HS framework evaluates this distortion through Dawson’s Girsanov transformation (Etheridge, 2000) for superprocesses.

The distorted version of (1) is given by

$$\frac{\partial X_{i,t}(x_i)}{\partial t} = u_{i,t}\frac{\partial X_{i,t}(x_i)}{\partial x_i} - R_{i,t}X_{i,t}(x_i) + f_{i,t}(x_i) + \underbrace{\sigma_{i,t}\varphi_{i,t}(x_i, X)X_{i,t}(x_i)}_{\text{Distortion}} + \sigma_{i,t}\sqrt{X_{i,t}(x_i)}\dot{\bar{W}}_{i,t}, \tag{25}$$

where $\varphi_{i,t}$ is a bounded function adapted to the filtration generated by $(X, \mathbb{F})$ and $\dot{\bar{W}}_{i,t}$ are white noises that are independent among different edges under the probability measure $\mathbb{Q} = \mathbb{Q}(\varphi)$ that is absolutely continuous with respect to $\mathbb{P}$. The Radon–Nikodým derivative of $\mathbb{Q}$ with respect to $\mathbb{P}$ is given by

$$\left.\frac{\mathrm{d}\mathbb{Q}}{\mathrm{d}\mathbb{P}}\right|_{\mathcal{F}_t} = \exp\left(\int_0^t\int_{\mathbb{X}}\varphi_s(x, X_s)Q(\mathrm{d}s,\mathrm{d}x) - \frac{1}{2}\int_0^t\int_{\mathbb{X}}\int_{\mathbb{X}}\varphi_s(x, X_s)\varphi_s(x', X_s)S(X_s;\mathrm{d}x,\mathrm{d}x')\mathrm{d}s\right). \tag{26}$$

We restrict ourselves to $\varphi$ for which (26) defines a true martingale. Here, $Q(\mathrm{d}s,\mathrm{d}x)$ is an orthogonal martingale measure (p.134 in Etheridge (2000)) that has the following covariance structure; on each $\Omega_i$,

$$Q(\mathrm{d}t,\mathrm{d}x)Q(\mathrm{d}t,\mathrm{d}x') = \delta(x_i - x_i')X_t(\mathrm{d}x_i)\mathrm{d}t \ \left(\equiv S(X_t;\mathrm{d}x,\mathrm{d}x')\mathrm{d}t\right), \ \ 0 < t \le T. \tag{27}$$

Then, the relative entropy of $\mathbb{Q}$ with respect to $\mathbb{P}$ at time $t$ is derived as follows (expectation under $\mathbb{Q}$ is denoted by $\mathbb{E}_{\mathbb{Q}}$):

$$\mathrm{REnt}_t(\mathbb{Q},\mathbb{P}) \equiv \mathbb{E}_{\mathbb{Q}}\left[\ln\left(\left.\frac{\mathrm{d}\mathbb{Q}}{\mathrm{d}\mathbb{P}}\right|_{\mathcal{F}_t}\right)\right] = \frac{1}{2}\mathbb{E}_{\mathbb{Q}}\left[\int_0^t\left\langle\varphi_s^2, X_s\right\rangle\mathrm{d}s\right]. \tag{28}$$

Indeed, by Girsanov's theorem, $Q(\mathrm{d}s,\mathrm{d}x)-\int_{\mathbb{X}}\varphi_s(x',X_s)S(X_s;\mathrm{d}x,\mathrm{d}x')\mathrm{d}s$ is an orthogonal martingale measure under $\mathbb{Q}$. Taking the logarithm of (26) and the expectation under $\mathbb{Q}$, the martingale part vanishes, and the remaining terms give $\frac{1}{2}\mathbb{E}_{\mathbb{Q}}\left[\int_0^t\int_{\mathbb{X}}\int_{\mathbb{X}}\varphi_s(x,X_s)\varphi_s(x',X_s)S(X_s;\mathrm{d}x,\mathrm{d}x')\mathrm{d}s\right]$, which equals the right-hand side of (28) by (27). The present relative entropy is a linear functional of $X$, which is convenient in both theory and application. Moreover, it vanishes if $\varphi\equiv 0$, i.e., if $\mathbb{P}\equiv\mathbb{Q}$.

An advantage of the HS framework is that it naturally evaluates model uncertainties in terms of relative entropy. In contrast, its disadvantage is that model uncertainties in diffusions or those such that $\mathbb{Q}$ are not absolutely continuous with respect to $\mathbb{P}$ cannot be handled.

### 3.4.2 Worst-case models

We consider a pair of optimization problems that give upper- and lower-bounds for the observation system (**Section 3.3**), which seek upper- and lower-bounds of the expectation of $\sum_{m=1}^{n_m}\langle\phi_m,X_{t_m}\rangle$ under $\mathbb{Q}$. By considering the relative entropy as a balancing term to control the size of model uncertainties, we set

**Upper-bound case**

$$\overline{\Phi}=\sup_{\varphi}\left\{\mathbb{E}_{\mathbb{Q}}\left[\sum_{m=1}^{n_m}\langle\phi_m,X_{t_m}\rangle\right]-\frac{w}{2}\mathbb{E}_{\mathbb{Q}}\left[\int_0^{t_{n_m}}\langle\varphi_s^2,X_s\rangle\mathrm{d}s\right]\right\} \tag{29}$$

and

**Lower-bound case**

$$\underline{\Phi}=\inf_{\varphi}\left\{\mathbb{E}_{\mathbb{Q}}\left[\sum_{m=1}^{n_m}\langle\phi_m,X_{t_m}\rangle\right]+\frac{w}{2}\mathbb{E}_{\mathbb{Q}}\left[\int_0^{t_{n_m}}\langle\varphi_s^2,X_s\rangle\mathrm{d}s\right]\right\}, \tag{30}$$

where “inf” and “sup” are explored for bounded and measurable mappings $\varphi:[0,T]\times\mathbb{X}\times\mathcal{M}_+\to\mathbb{R}$ adapted to the filtration generated by $(X,\mathbb{F})$, and $w>0$ is a weight constant implicitly representing the estimated level of model uncertainties due to (28). Here, a larger $w$ implies a larger weighting on the relative entropy and hence assumes a small degree of uncertainty.

In the present setup, the total observations $\sum_{m=1}^{n_m}\langle\phi_m,X_{t_m}\rangle$ (i.e., the overall abundance of eDNA) are used as a metric, and its worst-case value is evaluated. This approach based on “uniform weights” ($w=const$) is the simplest possible choice, and the design of the metric and the varying levels of confidence across different edges can be incorporated through natural extensions.

### 3.4.3 Optimization results

We show that the two optimization problems (29)-(30) are solved through Laplace functionals. The proof is based on solving proper Hamilton–Jacobi–Bellman (HJB) equations in infinite dimensions (Ocello, 2025) along with a recursive argument similar to that for proving **Proposition 3**.

***Proposition 4***

*Assume $X_0 \equiv 0$. Then, the following items hold true.*

***(a)*** *For the upper-bound case, if $w$ is sufficiently large such that*

$$w > \left( \sum_{m=1}^{n_m} \left\| \phi_m \right\|_\infty \right) \max_{i=1,2,\ldots,n+1} \int_0^T \frac{\sigma_{i,s}^2}{2} e^{-\int_s^T R_{i,v} \mathrm{d}v} \mathrm{d}s, \tag{31}$$

*then*

$$\overline{\Phi} = w \ln \left( \mathbb{E}_{\mathbb{P}} \left[ \exp \left( \frac{1}{w} \sum_{m=1}^{n_m} \left\langle \phi_m, X_{t_m} \right\rangle \right) \right] \right). \tag{32}$$

***(b)*** *For the lower-bound case,*

$$\underline{\Phi} = -w \ln \left( \mathbb{E}_{\mathbb{P}} \left[ \exp \left( -\frac{1}{w} \sum_{m=1}^{n_m} \left\langle \phi_m, X_{t_m} \right\rangle \right) \right] \right). \tag{33}$$

According to **Proposition 4**, the two optimization problems essentially reduce to computing the Laplace functionals of the form (23).

For the upper-bound case, if $R$, $\sigma$, and $\lambda_{l,m} = \overline{\lambda}$ are considered constants and the supports of $\rho_l$ are separated from each other, then a simple sufficient condition for (31) is

$$w > n_m n_o \frac{\max_l \left\| \rho_l \right\|_\infty}{\min_{l,m} A_{l,m}} \frac{\sigma^2 \overline{\lambda}}{2R} := \overline{w}. \tag{34}$$

One may design the coefficient $w = c\overline{w}$ with a constant $c > 1$ representing the degree of robustness so that its connection to the observation system is considered. The condition (34) implies that we need to set a more optimistic value of $w$ as the total number of observation opportunities and wells increase, or the nominal sampling water volume $\overline{\lambda}$ increases, all of which potentially contribute to a more accurate evaluation of eDNA dynamics. A smaller decay rate $R$ or larger noise intensity $\sigma$ also enforces more optimistic uncertainty evaluations, under which the worst-case models cannot be well defined due to uncontrollably large model uncertainties. Finally, $\rho_l$ that is more concentrated at an observation point needs to be managed through a large $w$, and a pointwise observation, i.e., the case where $\rho_l$ is replaced by Dirac’s delta, cannot be managed within the present framework due to the measure-valued nature of solutions to our SPDE.

***Remark 5.*** The condition (31) for the upper-bound case guarantees that $\overline{\Phi} < +\infty$ and plays a role in well-defining solutions to the associated HJB equation. No such bound for $w$ is necessary for the lower-bound case. Additionally, considering the form of the optimal $\varphi$ (**Proof of Proposition 4**), the upper-bound case represents a world where eDNA persists longer than it actually does, while the lower-bound represents a world where it disappears more rapidly.

# 4. Application

The purpose of this section is to demonstrate an application of the framework. It does not constitute a comprehensive statistical estimation.

## 4.1 Study site and problem description

We study eDNA dynamics of the diadromous fish *P. altivelis* in the midstream Hii River, a Class-A River in the San-in area, Shimane Prefecture, Un-nan City, Japan (for a schematic diagram of the target river system, see **Fig. 2**). *P. altivelis* migrates between this river system and the Sea of Japan every year, and this study focuses on their upstream migration in spring to summer, which occurs from March to July each year. Details about the life history of *P. altivelis* are found in the literature (e.g., Tsukamoto and Uchida (1992)) and are not explained here because our focus is not on whole life-history modeling.

The study site is around the confluence point of the mainstream Hii River and a branch Mitoya River, which is modeled as a network domain having one downstream edge ($\Omega_1$: downstream Hii River) and two upstream edges ($\Omega_2$: upstream Hii River, $\Omega_3$: Mitoya River). There are two public observation sites of hourly water level and flow discharge in $\Omega_2$ (Kisuki: 35°17′29″N, 132°53′45″E) and $\Omega_3$ (Shin-Mitoya: 35°17′38″N, 132°52′49″E), which are available at Water Information System (2026). We used a ten-year dataset (September 1 in 2016 to August 31 in 2026 for water level and September 1 in 2016 to December 31 in 2024 for discharge; the discharge data since 2025 are not currently available at the time of writing this manuscript) plotted in **Fig. 3**. The flow velocity and the cross-sectional area are given as piecewise linear in time except for the cross-sectional area for the downstream Hii River. Its time series is constructed so that the conservation condition (3) of water mass is satisfied.

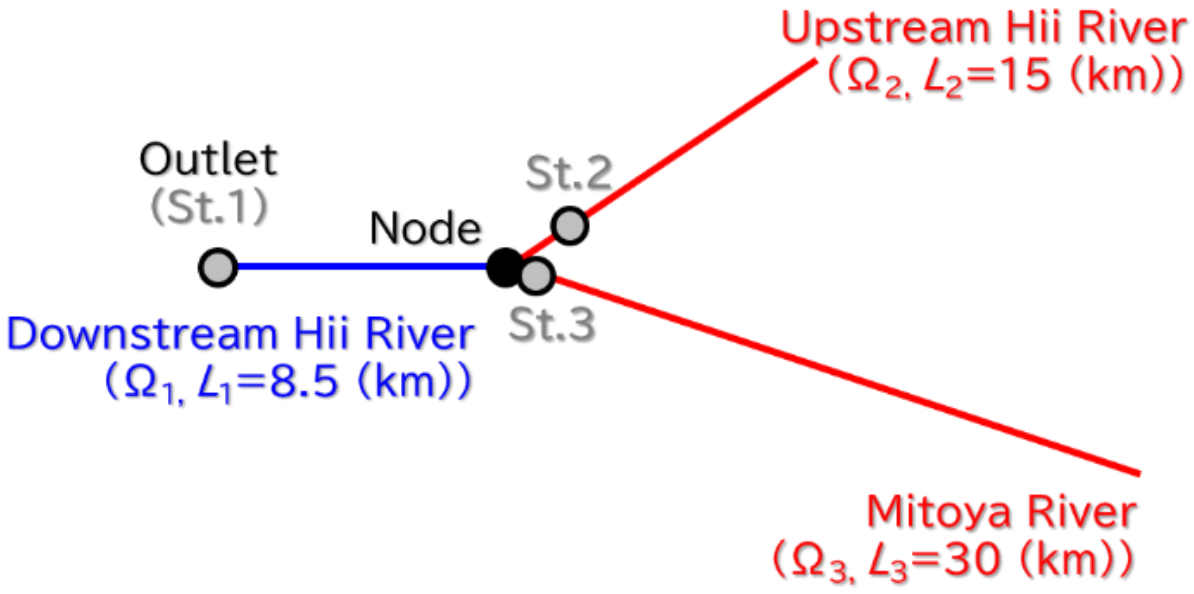

**Fig. 2** Schematic diagram of the target river system

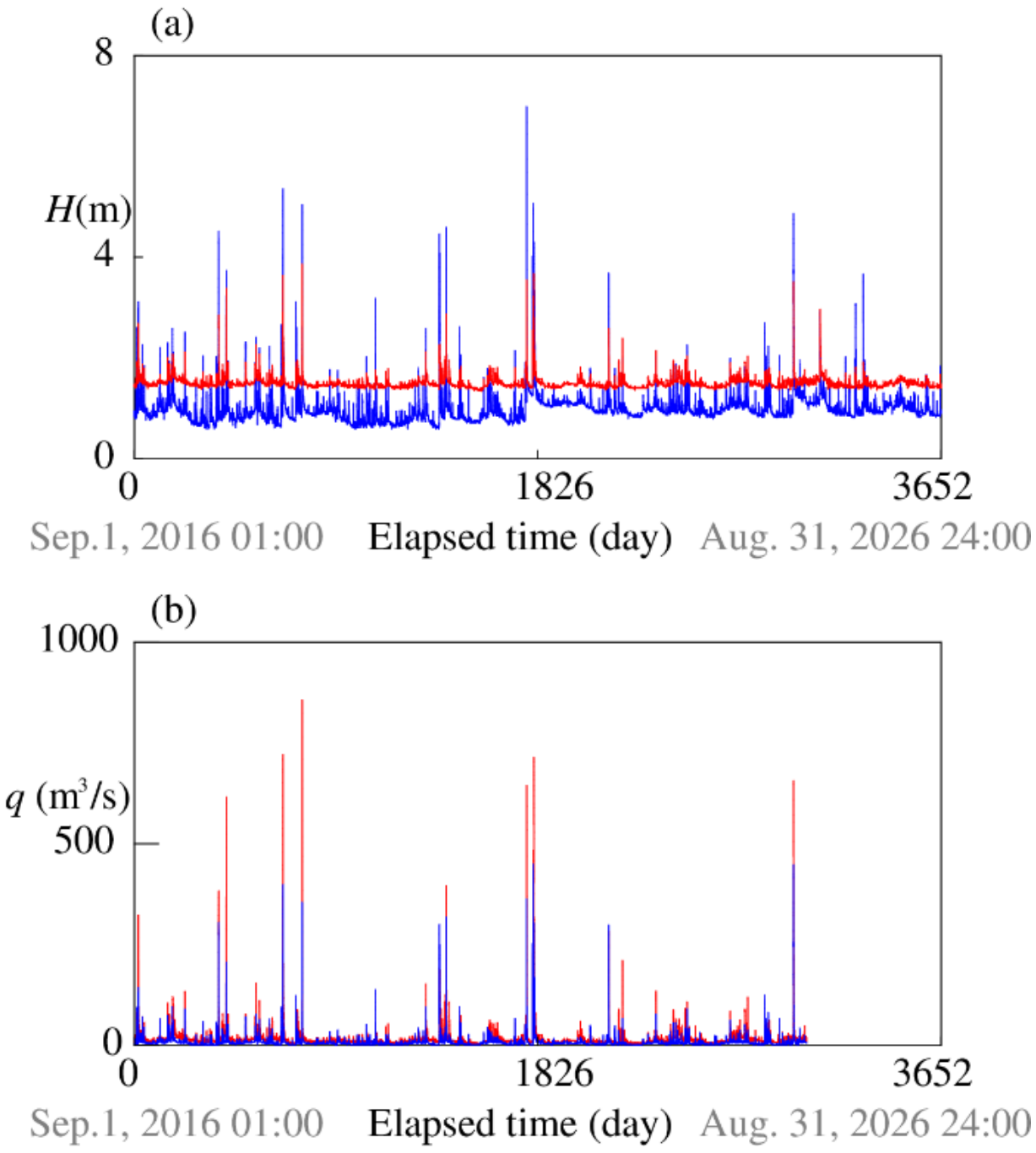

**Fig. 3** (a) water elevation and (b) flow discharge at Kisuki (red) and Shin-Mitoya (blue)

## 4.2 eDNA data

We conducted eDNA sampling analysis in 2025. We have one water sampling point for the eDNA of *P. altivelis* for each river reach, and hence, $n_l = 3$. The sampling points are numbered St.1 (8.4 (km) downstream from the node along $\Omega_1$: 35°20'29.83"N, 132°49'17.30"E), St.2 (2.3 (km) upstream from the node along $\Omega_2$: 35°17'35"N, 132°53'51"E), and St.3 (1.3 (km) upstream from the node along $\Omega_3$: 35°18′06.87″N, 132°53′23.43″E); see also **Fig. 2**. The sampling interval is almost one week from April to November (**Fig. 4)**; for numerical data, see **Appendix C**. The volume of water samples collected at each survey is 1 (L). The qPCR (run 50 cycles for each well) based on the primers of Yamanaka and Minamoto (2016) for *P. altivelis* was used, and the procedure of analysis basically followed the Environmental DNA Sampling and Experiment Manual Ver 3.0 (The eDNA Society, 2026). The collected water samples were stored at $-20$ (°C). Glass fiber filter papers (pore size of 0.6 (μm)), a DNeasy Blood & Tissue Kit (QIAGEN) for DNA extraction, and the THUNDERBIRD Probe qPCR Mix (TOYOBO) with a hydrolysis probe were used in the laboratory analysis. We extracted 1 (L) water for each water sample. eDNA was eluted in 100 (μL), and 1 (μL) of the eluates was used as the template for each well; hence, each well corresponds to $\bar{\lambda} = 10$ (mL) of the original water sample. The total number of wells for each sample is $n_o = 3$. The total number of plates is eleven. The recovery rate during filtration and extraction is not available, and hence, the data in **Fig. 4** are apparent eDNA concentrations.

The two peaks in **Fig. 4** represent the upstream migration of juveniles and downstream migration of adults for spawning; we focus on the former, while our numerical data may be useful for the other researchers. At this stage, it is not possible to determine when the upstream migration has been terminated in 2025, and hence, we need to use some empirics to address this issue. By assuming that the completion of the upstream migration occurred during the two peaks, we decided to use $n_m = 16$ data points from April 3 to July 24, around which the first peak is sufficiently attenuated, while it is distant from the second peak. Perturbing this threshold by a couple of days to ten days does not lead to any qualitative changes in the results discussed later. If a method was developed in the future to clearly distinguish the completion of upstream migration, this drawback could be overcome.

Finally, the domain of spatiotemporal eDNA dynamics is determined as follows. The most downstream point St. 1 is 100 (m) upstream of the outlet of the river network to meet **Assumption 1**, while positioning St. 1 to the outlet does not affect the computational results obtained below. The length of the downstream Hii River is determined as $L_1 = 8.5$ (km). The lengths of the upstream Hii River and Mitoya River are determined as $L_2 = 15$ (km) and $L_3 = 30$ (km), respectively, following Yoshioka (2026a).

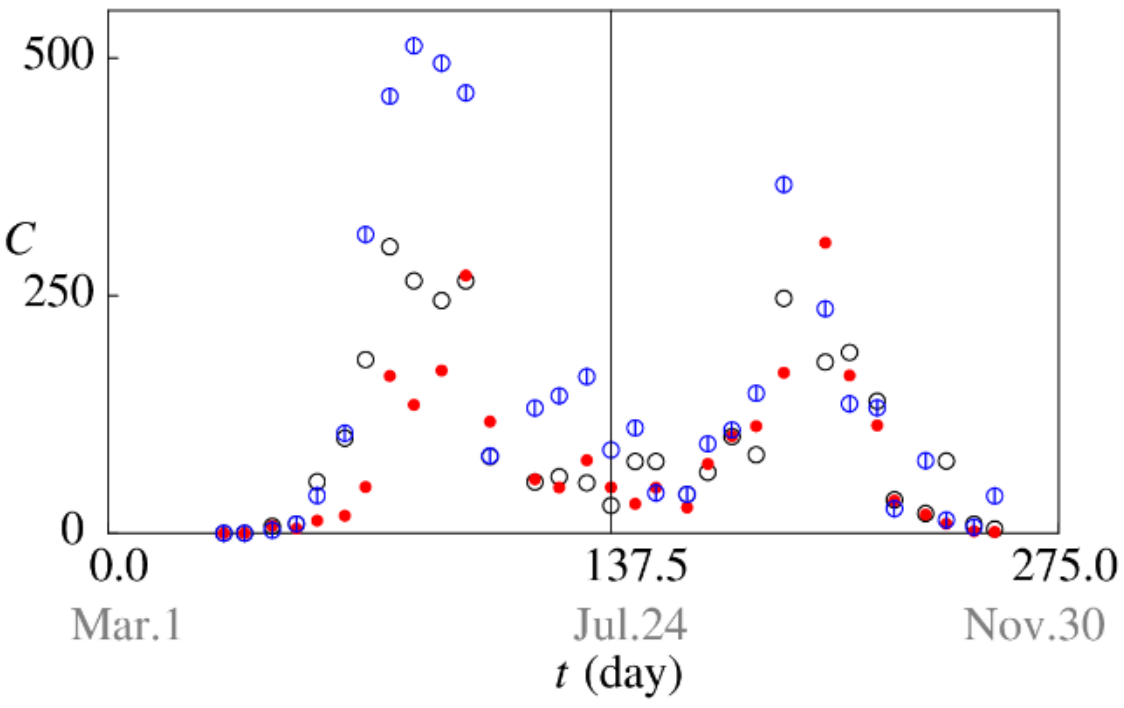

**Fig. 4** eDNA concentration (copies/mL) at St. 1 (black unfilled circles), St. 2 (red filled circles), and St. 3 (blue lined circles)

## 4.3 Model identification

In the rest of **Section 4**, the beginning of March 1 in 2025 is set to be the time $t = 0$.

### 4.3.1 Flow velocity

The symbols $\Delta$ and $h$ in this subsection are unrelated to those in **Appendix A**. Flow velocities for the upstream reaches in 2025 are modeled by using the empirical approach based on Manning’s formula (Eq. (5.93) in Castro-Orgaz and Hager (2019)) as explained below. By assuming that each river reach has a rectangular cross-sectional shape, Manning’s formula that describes the relationship among the roughness coefficient $\varpi > 0$ ($s/m^{1/3}$), channel slope $I > 0$ (-), discharge $q$ ($m^3/s$), channel width $b > 0$ (m), water level $H$ (m), and reference level $\Delta$ (m), with the water depth being $h = H - \Delta \geq 0$ (m), gives

$$q = \Xi \left( H - \Delta \right)^{\frac{5}{3}}, \tag{35}$$

with $\Xi = b\sqrt{I}/\varpi > 0$. The cross-sectional area is $bh$, and the flow velocity is $u = q/(bh)$. The couple $(H, q)$ is available from the data, and the constants $\Xi$ and $\Delta$ are identified by fitting (35) against the data before 2025. Then, we estimate the velocity and cross-sectional area for 2025 by using the fitted model. The fitted values of $\Xi$ and $\Delta$ for the Mitoya River $\Omega_3$ have been obtained in Yoshioka et al. (2026) ($\Delta_3 = 0.54$ (m), $\Xi_3 = 28.0$ ($m^{4/3}/s$)), and this study fits that for the upstream Hii River $\Omega_2$ ($\Delta_2 = 1.27$ (m), $\Xi_2 = 168.6$ ($m^{4/3}/s$)); see also **Appendix C**.

The channel widths of the three river reaches are determined as $b_1 = 130$ (m), $b_2 = 100$ (m), and $b_3 = 40$ (m)[1], which are representative values including the points near the sampling locations. The identification method explained above cannot be applied to the downstream reach due to the lack of data, so we employ a different approach. The discharge at this reach in 2025 is computed as $q_1 = q_2 + q_3$ to meet the condition (3), and we specify a standard coefficient value $\varpi = 0.04$ ($s/m^{1/3}$) for natural rivers (Table 3.2 in Castro-Orgaz and Hager (2019)). Based on public information from Ministry of Land, Infrastructure, Transport and Tourism (2026), we set the channel slope $I_1 = 1/1000$ (-) for the downstream Hii River. Then, the water depth is obtained as $h_1 = \left(q_1/\Xi_1\right)^{3/5}$; see also **Appendix C**.

### 4.3.2 Decay and shedding

Since currently no empirical data on the decay rate $R$ of *P. altivelis* in the field are available, its value is determined from the literature. The decay rate is set as $R = 0.091\,(1/\text{h}) = 2.184\,(1/\text{day})$, which is the value measured for *P. altivelis* eDNA (amplicon length 131 bp) at a water temperature of 30 (°C) (Tsuji et al., 2017; Supplementary Table 1 in Saito and Doi (2021)). We also examined the other values of $R$ in the same literature; $R = 0.024\,(1/\text{h}) = 0.576\,(1/\text{day})$ for a water temperature of 10 (°C) and $R = 0.058\,(1/\text{h}) = 1.392\,(1/\text{day})$ for a water temperature of 20 (°C) and found the superior performance of the model with $R = 2.184\,(1/\text{day})$; see **Appendix B.1**. In the field, eDNA decay may occur more rapidly than in a water tank (e.g., due to microorganisms, ultraviolet radiation, and attachment to the riverbed); therefore, the upper limit of the range of experimental values has been selected as the effective decay rate.

We do not have enough data for spatiotemporal population dynamics of *P. altivelis* in the Hii River system and therefore assume a simple model for the shedding rate. We model the shedding rate $f$ through an apparent coefficient multiplied by the average of the CIR bridge (Yoshioka, 2026b), whose shape was identified from multiyear daily fish counts (Yoshioka and Louriki, 2026). A more mechanistic approach would be to express it through the biomass of *P. altivelis*, combining an allometric relationship between shedding and body weight (Yates et al., 2021) with the seasonal body-weight distribution predicted by a growth model; this will be addressed in future research.

[1] Google Earth Pro, Photographs taken on September 12, 2026.

The present shedding rate $f$ (copies $m^2$ / (mL day) on the network is set as follows:

$$f_{i,t}\left(x_i\right) = f_0 \max\left\{\frac{t-t_f-x_i/v}{T_f}\left(1-\frac{t-t_f-x_i/v}{T_f}\right),0\right\}^{10} \quad \text{if } i=1 \tag{36}$$

and

$$f_{i,t}\left(x_i\right) = p_i f_0 \max\left\{\frac{t-t_f-\left(x_i+L_1\right)/v}{T_f}\left(1-\frac{t-t_f-\left(x_i+L_1\right)/v}{T_f}\right),0\right\}^{10} \quad \text{if } i=2,3. \tag{37}$$

Here, $v=1$ (km/day) is the mean ground speed of the fish along the river reaches, $t_f \in \mathbb{R}$ is the time shift, $T_f > 0$ is the duration of upstream migration, $f_0 > 0$ (copies $m^2$ / (mL day)) is a scaling constant, and $p_i \geq 0$ is the diversion rate of the fish to the $i$ th edge at the node with $p_2 + p_3 = 1$. The power “10” comes from the estimation from multiyear daily migration in the Nagara River, which is different from the Hii River but is a river where a large amount of fish count data is available (Yoshioka and Louriki, 2026).

We set $T_f = 120$ (day) considering the previous results that the migration duration of *P. altivelis* has been estimated to be approximately 120 days (Yoshioka et al., 2026; Yoshioka and Louriki, 2026). The parameters to be identified are therefore $t_f, f_0, p_2$, which are estimated by a grid-search approach of minimizing the least-squares error between the observed eDNA concentration and modeled average eDNA concentration at all observation points and dates. The examined parameter range is

$$\left(f_0, t_f, p_2\right) = \left(10^8 \times i_1,\ i_2,\ 0.01 i_3\right) \text{ (copies m}^2\text{ / (mL day), day)} \tag{38}$$

with $i_1 = 100,101,...,500$, $i_2 = 0,1,,...,20$, and $i_3 = 0,1,...,100$. Consequently, the following estimated values are obtained: $\left(f_0, t_f, p_2\right) = \left(10^8 \times 406,\ 14,\ 0.41\right)$ (copies $m^2$ / (mL day), day, -). **Fig. 5** compares the observed and modeled average eDNA concentrations.

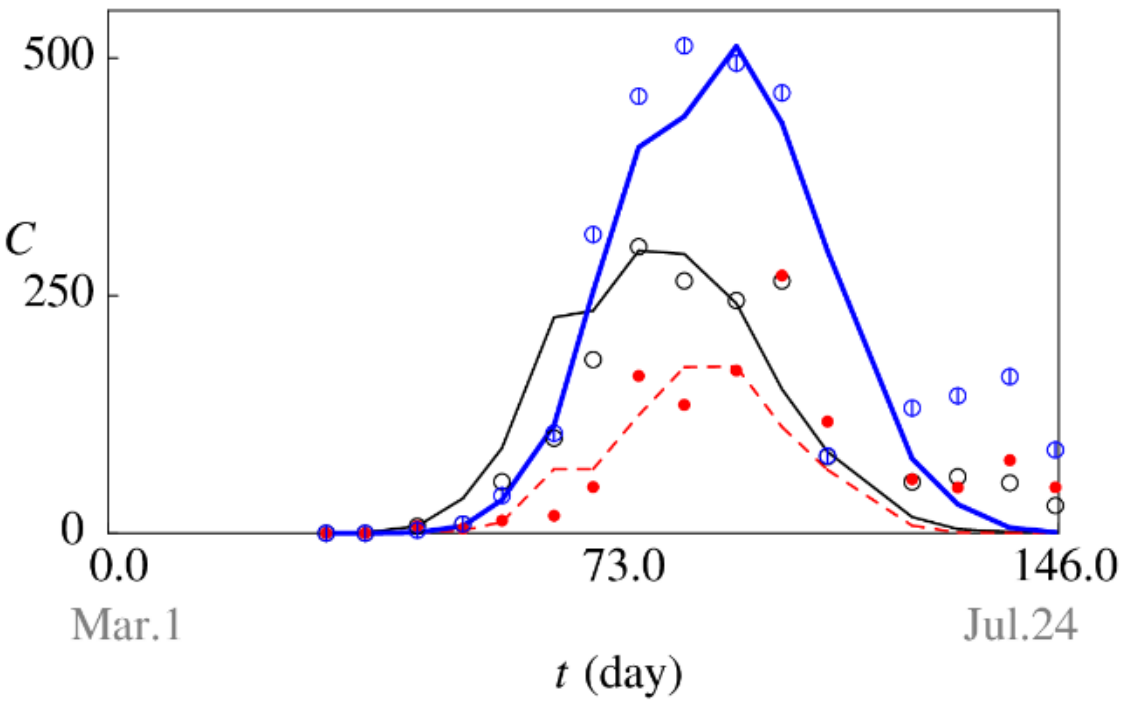

**Fig. 5** Comparison between the observed eDNA concentration (copies/mL) and modeled average eDNA concentration (copies/mL): observed at St.1 (black unfilled circles), modeled at St.1 (black line), observed at St.2 (red filled circles), modeled at St.2 (red broken line), observed at St.3 (blue lined circles), and modeled at St.3 (blue bold line)

### 4.3.3 Noise intensity

If the weight function $\rho_l = \rho$ has the support length $\bar{\zeta}\bar{u}$ ($\bar{\zeta} > 0$ represents the sampling interval and $\bar{u}$ the flow velocity at the sampling), then the variance of the observed eDNA is proportional to $\sigma^2 / \left(\bar{\zeta}\bar{u}\right)$ if $\bar{\zeta}\bar{u}$ is much shorter than the scale of the spatial variation of the average. This implies that the calibrated $\sigma$ depends on $\bar{\zeta}\bar{u}$ only through $\sigma^2 / \left(\bar{\zeta}\bar{u}\right)$ (**Appendix B.2**). The noise intensity $\sigma$ does not affect the average eDNA concentration used for the model identification above. Moreover, the analysis in **Section 4.4.2** depends on $\sigma$ and $w$ only through the ratio $\sigma^2 / w$, because they enter a Riccati equation only through $\sigma^2 / w$ (see **Proof of Proposition 4**); consequently, $\bar{\Phi}$, $\underline{\Phi}$, and the condition (34) are functions of this ratio. We therefore set $\sigma = 1$ ($\text{copies}^{1/2}$ $\text{km}^{1/2}$ / ($\text{mL}^{1/2}$ $\text{day}^{1/2}$)) as a normalization; the results for another value of $\sigma$ are obtained by replacing $w$ with $w\sigma^2$, except for the relative entropy, which is multiplied by $\sigma^{-2}$ at a fixed ratio $\sigma^2 / w$.

## 4.4 Results and discussion

### 4.4.1 Estimated model

**Fig. 5** shows that the estimated model captures the unimodal shape of the observed eDNA concentration data of *P. altivelis* at each observation point, reproducing the rising limbs of the eDNA concentration time series. In contrast, the profiles after falling limbs are underestimated by the model for all the observation points, which is due to the modeling limitations such that the proposed shedding rate only represents the upstream migration process. A potential factor that affects the discrepancy between the observed and modeled eDNA concentrations, other than stochastic fluctuations and observation errors, is the annual release of farmed fish into the river system from late April to early May. Other potential factors include the existence of small tributaries between St.1 and the confluence point and establishment of territories of the fish in the river system, both of which are not considered in the model. While modeling these unresolved phenomena may require the acquisition of more detailed, large-scale spatiotemporal data, the results also suggest that it is possible to reproduce actual data to a certain extent by focusing solely on the upstream migration process. Additionally, it is also possible that a plate effect (i.e., synchronization of errors resulting from processing samples on the same plate) is present in the observed data. Indeed, the measurement of eDNA concentrations through qPCR was conducted for several sampling dates on the same plate (**Appendix C**). At this stage, it is not possible to separate the plate effect from the actual concentration fluctuations within the river. Such uncertainties provide the motivation for applying the HS framework in this case study.

The data and models obtained also provide other important insights. For example, the estimated value $p_2 = 0.41$ suggests that approximately 60% of migrants selected the Mitoya River in 2025. The Mitoya River is narrower and has a lower volume of water than the upstream Hii River and is therefore considered to have a smaller total area suitable for the habitation of *P. altivelis*. Given the near-total absence of prior analysis regarding whether *P. altivelis* prefers to ascend main rivers or their tributaries, the ecological implications of the present finding are significant. Since the flow velocities in both rivers are estimated to be comparable (**Appendix C**), it is unlikely that the observed results are attributable solely to rheotaxis, at least in the context of this case study. Various other factors could be involved in the upstream migration of *P. altivelis*, such as the geometric configuration at the river confluence or differences in water quality. A detailed analysis of these elements remains a task for future research.

### 4.4.2 Model uncertainties and influences of errors

We apply the HS framework to the present model. More specifically, first, we compute $\overline{\Phi}$ and $\underline{\Phi}$ for each value of $w$. We also compute the associated relative entropy, which is given by

$$\mathrm{REnt}^{*} = \mathrm{REnt}_{t_{n_m}}\left(\mathbb{Q}^{*}, \mathbb{P}\right) = \frac{1}{2}\mathbb{E}_{\mathbb{Q}^{*}}\left[\int_{0}^{t_{n_m}} \left\langle \left(\varphi_s^{*}\right)^2, X_s \right\rangle \mathrm{d}s\right], \tag{39}$$

by exploiting the envelope theorem (**Appendix B.3**).

Here, we formulate the test function (22) with $\rho_l$ being given by $\rho_l = \Lambda^{-1}\mathbb{I}\left(\left[x^{(i)}, x^{(i)} + \Lambda\right]\right)$ with the support length $\Lambda = O\left(10^{-2}\right)$ (km), where $x^{(i)}$ is the location of St.*i*. Unless otherwise specified, we set $\Lambda = 0.06$ (km). For the upper-bound case, we must choose a sufficiently large $w > 0$, so that the condition (31) (or as a simper alternative (34)) holds true. Nevertheless, in the present setting, the conditions for an “explosion” of the solutions to the Riccati equations (e.g., (94) and its versions for generic $m$) are effectively determined for each characteristic curve and can be evaluated by the sum of the observation weights associated with the passage of a single water mass. If the residence time of the eDNA parcel is shorter than the observation interval, then the sum of $\left\|\phi_m\right\|_{\infty}$ on the right-hand side of (31) corresponds to the weight of at most one observation, and the lower bound becomes independent of the number of observations. In the present case, the upper-bound is well-defined for $w \geq 0.3$.

Below, we set the test function $\phi_m = \sum_{l=1}^{n_l} \frac{\rho_l}{A_{m,l}}$, which is a normalized version of (22) with $\lambda_{l,m}$ being replaced by the nominal value $\overline{\lambda}$, and introduce the normalized total eDNA concentration

$$\mathrm{Rat}^{*} = \mathbb{E}_{\mathbb{Q}^{*}}\left[\sum_{m=1}^{n_m} \left\langle \phi_m, X_{t_m} \right\rangle\right] \Big/ \mathbb{E}_{\mathbb{P}}\left[\sum_{m=1}^{n_m} \left\langle \phi_m, X_{t_m} \right\rangle\right]. \tag{40}$$

This quantity is the ratio of concentrations between the benchmark and distorted models and equals 1 when there are no model uncertainties. Its denominator value is 5165 (copies/mL).

**Fig. 6** shows the computed relationship between $w$ and $\mathrm{Rat}^{*}$ for both upper- and lower-bound cases, showing that the computed $\mathrm{Rat}^{*}$ for both upper- and lower-bound cases converge to an asymptotic value at $w \to +\infty$. Considering that the multiplicative errors introduced through plate effects are 1.35, **Fig. 6** implies that a reasonable choice in the present case study is $w = O\left(10^{-1}\right)$, such as $w = 0.4$. Here, the magnitude of the plate effect is estimated from the standard Std3 (approximately 260.1 (copies/μL)), which was used as the reference for converting the measured values into the reported concentrations on each plate. The standard deviation of its measured values among the plates was 0.131 in $\log_{10}$, corresponding to a multiplicative error of approximately $10^{0.131} \approx 1.35$. Note that estimating the plate effects in the proposed observation system relies on the well-level Ct values and the standard curves of each plate, in addition to the reported concentrations.

**Fig. 7** shows the computed relationship between $w$ and $\mathrm{REnt}^*$ for both the upper- and lower-bound cases. **Table 1** shows the associated pairs $\left(\mathrm{Rat}^*, \mathrm{REnt}^*\right)$. The numerical accuracy is examined in **Appendix B.4**. Based on these results, one possible approach is to apply the HS framework while assuming a relative entropy. The relative entropy values corresponding to $w = 0.4$ are 6426.54 (upper-bound case) and 1513.20 (lower-bound case), suggesting that $\mathrm{REnt}^* = O\left(10^3\right)$ under $\sigma = 1$. While relative entropy is relatively easy to handle from a mathematical perspective, calculating its value from actual data may not always be straightforward. Therefore, rather than forcing such an attempt, it might be more elegant to simply view it as a convex penalty function for uncertainty. For example, it would be advisable to use it as a supplementary numerical indicator, specifically to observe at what value of $w$ sudden fluctuations occur. In the present case, it is approximately 0.3 to 0.4.

In the context of *P. altivelis*, the issues associated with underestimating or overestimating eDNA concentrations are as follows. The underestimation may lead to excessive stocking and could increase pressure to intensify culling of predators of the fish, such as cormorants or other water birds, potentially disrupting the balance of the ecosystem. Additionally, underestimation may result in overly stringent fishing regulations, such as delaying the opening of the fishing season or expanding no-fishing zones, causing economic losses for fisheries cooperatives and recreational anglers. In contrast, overestimation could delay conservation efforts or lead to overfishing. It also probably prompts the relaxation of regulations or the extension of fishing seasons and may result in insufficient stocking, where the necessary number of fish are not released.

As described above, the specific risks that warrant concern vary depending on the perspective from which the resource management of *P. altivelis* is approached. The HS framework proposed in this study can address both perspectives.

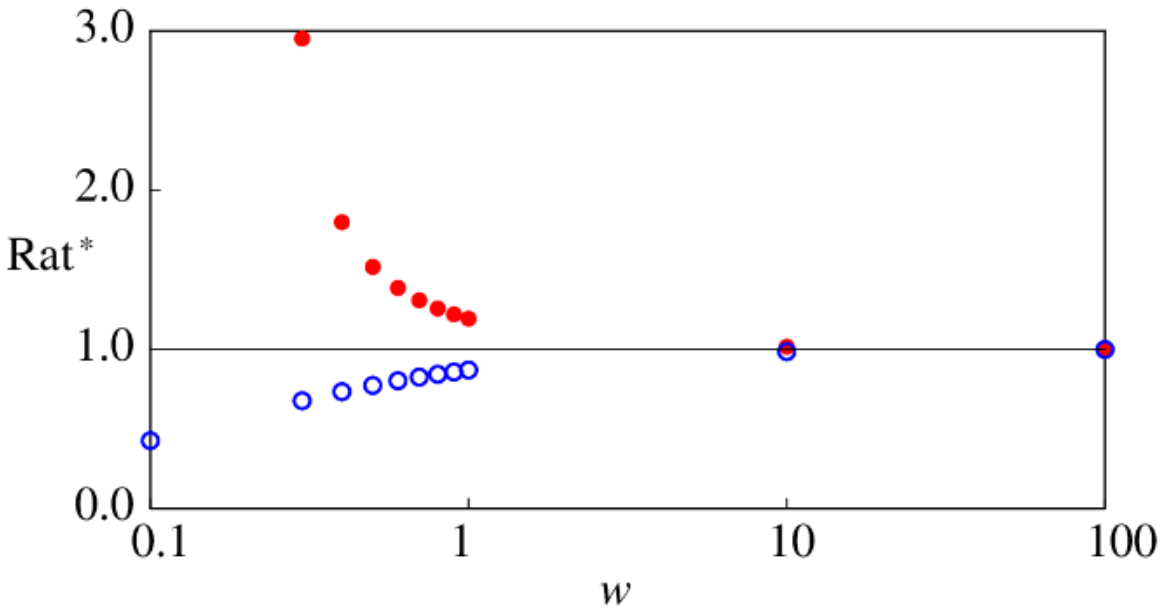

**Fig. 6** Computed relationship between $w$ and $\mathrm{Rat}^*$ for upper- (red filled circles) and lower-bound cases (blue unfilled circles)

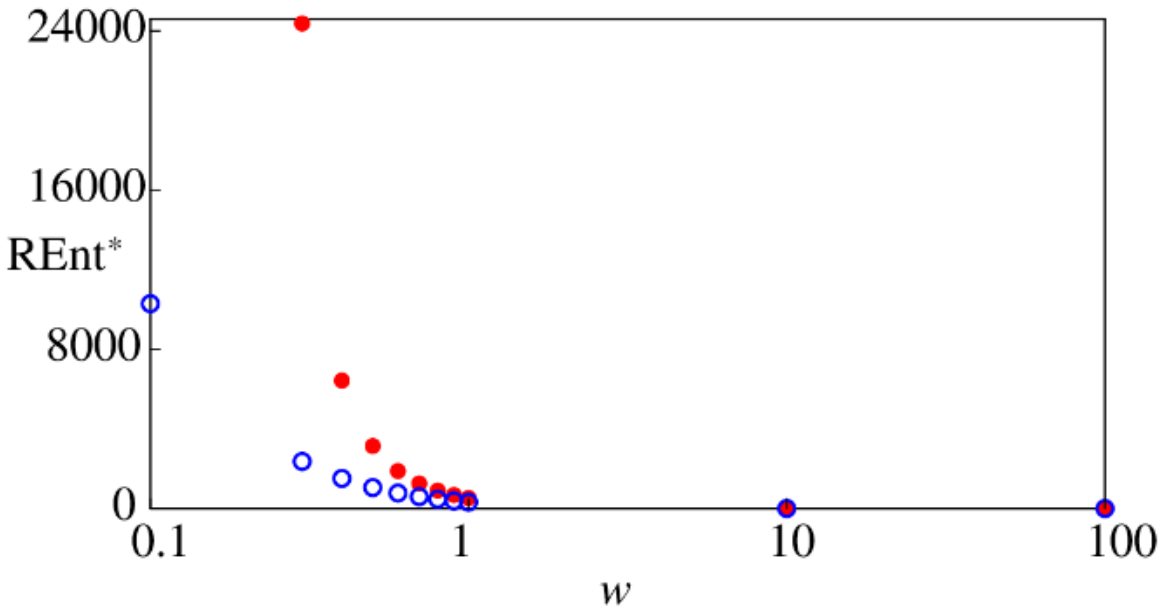

**Fig. 7** Computed relationship between $w$ and $\mathrm{REnt}^*$ for upper (red filled circles) and lower-bound cases (blue unfilled circles)

**Table 1** Computed pairs of $\left(\mathrm{Rat}^*, \mathrm{REnt}^*\right)$

| | Upper-bound | | Lower-bound | |
| --- | --- | --- | --- | --- |
| $w$ | $\mathrm{Rat}^*$ | $\mathrm{REnt}^*$ | $\mathrm{Rat}^*$ | $\mathrm{REnt}^*$ |
| 0.3 | 2.950 | 24361.66 | 0.677 | 2365.36 |
| 0.4 | 1.798 | 6426.54 | 0.733 | 1513.20 |
| 0.5 | 1.517 | 3138.84 | 0.773 | 1053.65 |
| 0.6 | 1.385 | 1881.66 | 0.802 | 776.74 |
| 0.7 | 1.307 | 1258.95 | 0.825 | 596.70 |
| 0.8 | 1.256 | 903.15 | 0.843 | 472.93 |
| 0.9 | 1.219 | 680.17 | 0.857 | 384.15 |
| 1.0 | 1.192 | 530.98 | 0.869 | 318.28 |

# 5. Conclusion

We proposed a novel mathematical framework that consistently covers the eDNA dynamics on river networks and a (dynamic) eDNA observation system, where the HS formalism for robust control was applied so that model uncertainties can be handled as well. Laplace functionals played a pivotal role in the proposed model, and their well-posedness was studied in detail. The structure of Laplace functionals helps in understanding how individual elements relate to observed values and enables analysis to be conducted without resorting to computationally intensive numerical methods. In addition, we also discussed a model tailored for upstream fish migration. Parameters in the proposed model were estimated for an existing river system, and its uncertainty analysis in the HS framework was demonstrated.

The proposed mathematical framework can also be applied to cases where flow velocity and population dynamics are described by more complex models, such as (S)PDEs. Randomness of the flow velocity, including its long memory, can also be incorporated; its effects on the ensemble statistics of eDNA in a single river reach are studied in a separate work (Yoshioka et al., 2026).

The affine structure in the proposed model has both advantages and disadvantages; this structure enabled us to derive the Laplace functionals as a convenient tool for analysis, while it is broken if we add some nonaffine nonlinearities into the model, such as a quadratic, logistic-like source term for the population dynamics. In such cases, the well-posedness results and analytical methods presented in this study will not be directly applicable, and the establishment of a distinct methodology seems to be needed. From an applied perspective, this paper presented a simplified model of eDNA shedding; however, this model could be further refined by incorporating finer spatiotemporal observations.

The proposed framework based on Laplace functionals can be applied formally regardless of the nature of the domain, e.g., whether it constitutes a network; however, when considering a multidimensional domain, the uniqueness for each path is likely not to hold true considering the examples of super-Brownian motion (e.g., Etheridge, 2000). Furthermore, it is necessary to acquire data that justify the effort of multidimensional mathematical modeling. A model that treats the release of farmed fish as a separate source term will also be explored.

Another issue that we did not address is the temporal changes in the topology of the river network. This issue will become critical if we consider eDNA dynamics in alpine regions close to headwaters, where the length of edges and their connectivity change dynamically (Botter et al., 2026). Even at lower altitudes, similar issues arise when drought causes river sections to dry up. We will continue field studies while pursuing further studies that aim at refining and broadening the applicability of our model.

# Appendix

## A. Proofs

Throughout **Appendix A**, $K > 0$ is a generic constant that depends only on $T$, the bounds of the coefficients in **Assumption 1**, and $X_0$, but not on the discretization parameter $J \in \mathbb{N}$, the labels $x, y$, or the time $t$. Its value may change from line to line.

We frequently use the following standard estimates. For a continuous local martingale $\left(M_t\right)_{t \in [0,T]}$ with $M_0 = 0$ and real number $p \geq 1$, the Burkholder–Davis–Gundy (BDG) inequality (Theorem 3.28 in Chapter 3 of Karatzas and Shreve (1991)) gives

$$\mathbb{E}\left[\sup_{0 \leq t \leq T} \left|M_t\right|^p\right] \leq K \mathbb{E}\left[\left\langle\left\langle M \right\rangle\right\rangle_T^{p/2}\right]. \tag{41}$$

For a nonnegative submartingale $\left(S_t\right)_{t \in [0,T]}$ and real number $\varepsilon > 0$, Doob’s maximal inequality (Theorem 3.8 in Chapter 1 of Karatzas and Shreve (1991)) gives

$$\mathbb{P}\left(\sup_{0 \leq t \leq T} S_t \geq \varepsilon\right) \leq \frac{\mathbb{E}\left[S_T\right]}{\varepsilon} \quad \text{and} \quad \mathbb{E}\left[\sup_{0 \leq t \leq T} S_t^2\right] \leq 4\mathbb{E}\left[S_T^2\right]. \tag{42}$$

In the proofs below, we may refer to these estimates without repeating their statements.

### *Proof of Proposition 1*

The proof is presented in several parts.

**Proof for part (a)**

**(a-1) Finite-dimensional system**

Following Yoshioka (2026a), we start from a finite-dimensional system, which is a system of SDEs that formally semidiscretizes the SPDE (1) in space. We discretize each edge $\Omega_i$ into $J$ cells $\omega_{i,j}$ ($j = 1, 2, ..., J$) whose centers are located at $x_{i,j} = \left(j - 1/2\right) h_i$ with the cell length $h_i = L_i / J$. The cell average $h_i^{-1} \int_{\omega_{i,j}} X_{i,t}\left(\mathrm{d}x_i\right)$ is approximated by the cellwise value $X_{i,t}^{(j)}$. We set $X_{i,t}^{(J+1)} \equiv 0$ for brevity. In the proofs of **Propositions** in this paper, we need to carefully address the dynamics around the node, which is a major feature of the proposed model.

With these preparations, we set the following system of Itô’s SDEs: for the upstream edges ($i = 2, 3, ..., n+1$),

$$\mathrm{d}X_{i,t}^{(j)} = \left(u_{i,t} \frac{X_{i,t}^{(j+1)} - X_{i,t}^{(j)}}{h_i} - R_{i,t} X_{i,t}^{(j)} + f_{i,t}\left(x_{i,j}\right)\right)\mathrm{d}t + \sigma_{i,t} \sqrt{X_{i,t}^{(j)}} \frac{1}{\sqrt{h_i}} \mathrm{d}B_{i,t}^{(j)}, \quad t > 0, \quad j = 1, 2, ..., J, \tag{43}$$

and for the downstream edge ($i = 1$),

$$\mathrm{d}X_{1,t}^{(j)} = \left(u_{1,t} \frac{X_{1,t}^{(j+1)} - X_{1,t}^{(j)}}{h_1} - R_{1,t} X_{1,t}^{(j)} + f_{1,t}\left(x_{1,j}\right) + F_{1,t}^{(j)}\right)\mathrm{d}t + \sigma_{1,t} \sqrt{X_{1,t}^{(j)}} \frac{1}{\sqrt{h_1}} \mathrm{d}B_{1,t}^{(j)}, \quad t > 0, \quad j = 1, 2, ..., J, \tag{44}$$

where

$$F_{1,t}^{(j)} = \begin{cases} \sum_{i=2}^{n+1} u_{i,t} h_1^{-1} X_{i,t}^{(1)} & (j = J) \\ 0 & (j < J) \end{cases}. \tag{45}$$

The initial conditions are $X_{i,t}^{(j)} = h_i^{-1} \int_{\omega_{i,j}} X_{i,t}(\mathrm{d}x_i) \geq 0$ ($i = 1,2,...,n+1$, $j = 1,2,...,J$).

The system (43)-(44) has a cascading nature such that $X_{i,t}^{(j)}$ are uniquely determined from upstream to downstream. For the upstream edges, the procedure is essentially the same as Steps 2-3 of Proof of Proposition 1 in Yoshioka (2026a). Their proof utilizes the fact that a specific class of affine processes has a unique, nonnegative strong solution, which holds true due to $u_{i,t} > 0$ and $f_{i,t} \geq 0$; see also Corollary 3.23 and Theorem 4.22 in Chapter 5 of Karatzas and Shreve (1991) and Section 1.2.1 in Alfonsi (2015). Note that the SDEs (43) can be solved independently in each upstream edge, and they do not depend on $X_{1,t}^{(j)}$ in the downstream edge. Consequently, the SDEs (43) admit a unique pathwise solution such that $X_{i,t}^{(j)} \geq 0$ ($i = 2,3,...,n+1$, $j = 1,2,...,J$). Having solved (43), the same strategy applies to the downstream edge by noting that $F_{1,t}^{(j)} \geq 0$.

We also derive several estimates about the system (43)-(44) that will be used later. For that purpose, we set the discrete measure

$$\tilde{X}_{i,t}(\mathrm{d}x_i) := h_i \sum_{j=1}^{J} X_{i,t}^{(j)} \delta(x_i - x_{i,j}), \quad i = 1,2,...,n+1, \tag{46}$$

where $\delta$ is Dirac’s delta. We use shorthand notations analogous to those stated in **Section 3.1**. For any $\phi \in C_{b,\mathbb{X}}^{\infty}$, we have

$$\mathrm{d}\left\langle \phi, \tilde{X}_t \right\rangle = -\left\langle \phi R_t, \tilde{X}_t \right\rangle \mathrm{d}t + \left\langle \phi f_t, \mathrm{d}x \right\rangle + \mathrm{d}\tilde{M}_t(\phi) + \left( h_1 F_{1,t}^{(j)} \phi_1(x_{1,J}) + \sum_{i=1}^{n+1} \sum_{j=1}^{J} u_{i,t} \left( X_{i,t}^{(j+1)} - X_{i,t}^{(j)} \right) \phi_i(x_{i,j}) \right) \mathrm{d}t \tag{47}$$

with the martingale

$$\tilde{M}_t(\phi) = \int_0^t \sum_{i=1}^{n+1} \sum_{j=1}^{J} \sigma_{i,s} \phi_i(x_{i,j}) \sqrt{X_{i,s}^{(j)}} \sqrt{h_i} \mathrm{d}B_{i,s}^{(j)} \tag{48}$$

whose quadratic variation is given by

$$\left\langle \left\langle \tilde{M}(\phi) \right\rangle \right\rangle_t = \int_0^t \sum_{i=1}^{n+1} \sum_{j=1}^{J} \sigma_{i,s}^2 \left( \phi_i(x_{i,j}) \right)^2 X_{i,s}^{(j)} h_i \mathrm{d}s = \int_0^t \left\langle \sigma_s^2 \phi^2, \tilde{X}_s \right\rangle \mathrm{d}s. \tag{49}$$

Here, $\left\langle \phi f_t, \mathrm{d}x \right\rangle = \sum_{i=1}^{n+1} \sum_{j=1}^{J} f_{i,t}(x_{i,j}) \phi_i(x_{i,j}) h_i$. The last term in (47) comes from the network structure and outflow from the outlet. By (45), we can reformulate this term as follows (we set $x_{i,0} = 0$):

$$
\begin{aligned}
& h_1 F_{1,t}^{(J)} \phi_1\left(x_{1,J}\right) + \sum_{i=1}^{n+1}\sum_{j=1}^{J} u_{i,t}\left(X_{i,t}^{(j+1)} - X_{i,t}^{(j)}\right)\phi_i\left(x_{i,j}\right) \\
&= \sum_{i=2}^{n+1} u_{i,t} X_{i,t}^{(1)} \phi_1\left(x_{1,J}\right) - \sum_{i=1}^{n+1} u_{i,t} X_{i,t}^{(1)} \phi_i\left(x_{i,0}\right) - \sum_{i=1}^{n+1} u_{i,t} \sum_{j=1}^{J}\left(\phi_i\left(x_{i,j}\right) - \phi_i\left(x_{i,j-1}\right)\right) X_{i,t}^{(j)} \\
&= -\sum_{i=1}^{n+1} u_{i,t} \sum_{j=1}^{J}\left(\phi_i\left(x_{i,j}\right) - \phi_i\left(x_{i,j-1}\right)\right) X_{i,t}^{(j)} - u_{1,t} X_{1,t}^{(1)} \phi_1\left(x_{1,0}\right) + \sum_{i=2}^{n+1} u_{i,t}\left(\phi_1\left(x_{1,J}\right) - \phi_i\left(x_{i,0}\right)\right) X_{i,t}^{(1)}.
\end{aligned} \tag{50}
$$

Then, by (47) and (50), we obtain

$$
\left\langle 1, \tilde{X}_t \right\rangle = \left\langle 1, \tilde{X}_0 \right\rangle - \int_0^t \left\langle R_s, \tilde{X}_s \right\rangle \mathrm{d}s + \int_0^t \left\langle f_s, \mathrm{d}x \right\rangle \mathrm{d}s - \int_0^t u_{1,s} \tilde{X}_{1,s}^{(1)} \mathrm{d}s + \tilde{M}_t(1). \tag{51}
$$

By **Assumption 1** and (49) along with classical Gronwall’s inequality, we obtain

$$
\mathbb{E}\left[\sup_{0 \le t \le T} \left\langle 1, \tilde{X}_t \right\rangle\right] \le K. \tag{52}
$$

By (51), we also have

$$
\left\langle 1, \tilde{X}_t \right\rangle \le \left\langle 1, \tilde{X}_0 \right\rangle + K + \tilde{M}_t(1) \le K + \tilde{M}_t(1), \tag{53}
$$

and hence

$$
\sup_{0 \le t \le T} \left\langle 1, \tilde{X}_t \right\rangle^2 \le K\left(1 + \sup_{0 \le t \le T}\left(\tilde{M}_t(1)\right)^2\right). \tag{54}
$$

Then, applying the Doob’s maximal inequality along with (49) yields

$$
\mathbb{E}\left[\sup_{0 \le t \le T} \left\langle 1, \tilde{X}_t \right\rangle^2\right] \le K. \tag{55}
$$

**(a-2) Tightness**

Now, we are moving to the tightness. We set a nondecreasing process

$$
\tilde{\mathbb{F}}_t := \int_0^t u_{1,s} X_{1,s}^{(1)} \mathrm{d}s, \tag{56}
$$

which is understood as the cumulative mass of eDNA that has flowed out of the domain until the time $t$. For any $\phi \in C_{b,\mathbb{X}}^{\infty}$, we set $\tilde{\mathbb{Y}}_t(\phi) := \left\langle \phi, \tilde{X}_t \right\rangle + \phi_1(0)\tilde{\mathbb{F}}_t$, where the second term here corresponds to the second last term in (50). We explain the reason for introducing $\tilde{\mathbb{F}}_t$. The mapping $t \to \left\langle 1, \tilde{X}_t \right\rangle$ is continuous in time, while a limit of $\tilde{X}_t$ may have atoms, and the total mass of eDNA jumps when an atom leaves through outlet (this is also why càdlàg paths are allowed in **Proposition 2(b)**). Since a $J_1$-limit of continuous functions is continuous, $\tilde{X}_t$ cannot be tight (in the $J_1$ topology; see Proposition VI.3.26 in Jacod and Shiryaev (2003)). Adding $\phi_1(0)\tilde{\mathbb{F}}_t$ to $\left\langle \phi, \tilde{X}_t \right\rangle$ avoids this theoretical difficulty.

Following Proof of Proposition 5 in Yoshioka (2026a), we show that the process $\tilde{\mathbb{Y}}_t$ is tight as a sequence of $J \in \mathbb{N}$, in the sense that it satisfies the Aldous criterion (e.g., Eq. (3.10) in Rudnicki and Wieczorek (2024)), but this follows from (52) and (55) combined with the fact that $|\phi|$ is strictly bounded on each edge. Here, we need to additionally handle the terms coming from the internal boundary condition, which is the last term in (50). For this term, we have the estimate: for any stopping times $S$ and $S'$ in $[0,T]$ such that $S \le S' \le \min\{S+\varsigma, T\}$ with some constant $\varsigma > 0$,

$$
\begin{aligned}
\mathbb{E}\left[\left|\int_S^{S'} \sum_{i=2}^{n+1} u_{i,s} X_{i,s}^{(1)} \left(\phi_1\left(x_{1,J}\right) - \phi_i\left(x_{i,0}\right)\right) \mathrm{d}s\right|\right] &\le K' \mathbb{E}\left[\int_S^{S'} \sum_{i=2}^{n+1} u_{i,s} h_i X_{i,s}^{(1)} \mathrm{d}s\right] \\
&\le KK' \mathbb{E}\left[\int_S^{S'} \sum_{i=2}^{n+1} h_i X_{i,s}^{(1)} \mathrm{d}s\right] \\
&\le KK' \varsigma \mathbb{E}\left[\sup_{0 \le t \le T} \left\langle 1, \tilde{X}_t \right\rangle\right] \\
&\le KK' \varsigma \\
&\underset{\varsigma \to 0}{\to} 0,
\end{aligned}
\tag{57}
$$

where $K' > 0$ is a constant that depends only on $\phi$ and $L_1 / L_i$, and we used the fact that $\phi$ is continuous at the node and is continuously differentiable on each edge, along with (52). The inequality (57) shows that the Aldous criterion is satisfied.

Next, because $\bar{\mathbb{X}}$ is compact, for any $\bar{\gamma} > 0$, the set $\left\{\gamma \in \mathcal{M}_+\left(\bar{\mathbb{X}}\right) : \gamma\left(\bar{\mathbb{X}}\right) \le \bar{\gamma}\right\}$ is compact in the weak topology due to Prohorov’s theorem (Theorem 13.29 in Klenke (2020)). By the nondecreasing nature of $\tilde{\mathbb{F}}_t$ and (51), we have

$$
\mathbb{E}\left[\sup_{0 \le t \le T} \tilde{\mathbb{F}}_t\right] = \mathbb{E}\left[\tilde{\mathbb{F}}_T\right] \le K. \tag{58}
$$

Because of $\tilde{\mathbb{Y}}_t(1) = \left\langle 1, \tilde{X}_t \right\rangle + \tilde{\mathbb{F}}_t$, (52), and (58), Markov’s inequality (Theorem 5.11 in Klenke (2020)) shows that the total mass $\tilde{\mathbb{Y}}_t(1)$ is bounded in the sense of probability. Finally, by Jakubowski’s criterion (Theorem II.4.1 in Perkins (2002)), $\tilde{\mathbb{Y}}_t$ is tight in $\mathbb{D}$. Since $\tilde{\mathbb{Y}}_t$ is continuous, so is any limit $\mathbb{Y}_t$.

**(a-3) Convergence**

We show a series of key estimates to identify the limit under $J \to +\infty$. In the sequel, for any $\phi \in C_{b,\mathbb{X}}^{\infty}$, we set $\|\phi\|_\infty = \sup_{x_i \in \Omega_i, i=1,2,...,n+1} \left|\phi(x_i)\right|$. In **part (a-3)**, all the limits are taken under $J \to +\infty$.

The first estimate is the error of the difference operator: for $i = 1,2,...,n+1$,

$$
\left|\sum_{j=1}^{J} u_{i,t} \frac{\phi_i\left(x_{i,j}\right) - \phi_i\left(x_{i,j-1}\right)}{h_i} X_{i,t}^{(j)} h_i - \left\langle u_t \frac{\partial \phi_i}{\partial x_i}, \tilde{X}_t \right\rangle_i\right| \le \left\|\frac{\partial^2 \phi}{\partial x_i^2}\right\|_\infty K h_i \left\langle 1, \tilde{X}_t \right\rangle_i + K \left\|\frac{\partial \phi}{\partial x}\right\|_\infty h_i X_{i,t}^{(1)}, \tag{59}
$$

where the last term comes from the term for $j = 1$. Note that the last term $h_i X_{i,t}^{(1)}$ does not necessarily vanish as $J \to +\infty$; however, the estimate (61) presented later with $\varepsilon = h$ shows that the expectation of its time integral over $[0,t]$ vanishes as $J \to +\infty$ (due to $x_{i,1} - x_{i,0} = h_i / 2$ and $h_i X_{i,t}^{(1)} \le \left\langle \mathbb{I}(U_h), \tilde{X}_t \right\rangle$ by definitions). Combined with (52), this shows that the left-hand side on (59) vanishes in the sense of integrals in $L^1$.

The second estimate is about the internal boundary condition:

$$\mathbb{E}\left[\left|\sum_{i=2}^{n+1} u_{i,s} X_{i,s}^{(1)} \left(\phi_1\left(x_{1,J}\right) - \phi_i\left(x_{i,0}\right)\right)\right|\right] \leq K \left\|\frac{\partial \phi}{\partial x_1}\right\|_{\infty} \sum_{i=2}^{n+1} h_i \mathbb{E}\left[X_{i,s}^{(1)}\right] \leq nK \left\|\frac{\partial \phi}{\partial x_1}\right\|_{\infty} \max_{i=2,3,\ldots,n+1} h_i \to 0 \tag{60}$$

by Step 5 in Proposition 6 of Yoshioka (2026a). The third estimate shows no mass accumulation near the node and outlet. Denoting by $U_{\varepsilon}$ the $\varepsilon$-neighborhood of the node or outlet, we have (proven in **Lemma A1** presented later)

$$\mathbb{E}\left[\int_0^t \left\langle \mathbb{I}\left(U_{\varepsilon}\right), \tilde{X}_s \right\rangle \mathrm{d}s\right] \leq K\left(h + \varepsilon\right), \tag{61}$$

where $h = \max\limits_{i=1,2,\ldots,n+1} h_i$ and $\mathbb{I}\left(U_{\varepsilon}\right)$ is the indicator function of $U_{\varepsilon}$ ($\mathbb{I}\left(U_{\varepsilon}\right) = 1$ when $x_i \in U_{\varepsilon}$ and $\mathbb{I}\left(U_{\varepsilon}\right) = 0$ otherwise. Similar notations will be used for some other sets).

The last estimate is about the identification of the quadratic variation, which is based on the estimate (61). For any $\varepsilon' \in \left(0, 2\right]$, passing to the limit in $\left(\tilde{M}_t\left(\phi\right)\right)^2 - \int_0^t \left\langle \sigma_s^2 \phi^2, \tilde{X}_s \right\rangle \mathrm{d}s$ requires uniform integrability, but by the BDG inequality, (49), (55), and Jensen's inequality, we obtain

$$\begin{aligned} \mathbb{E}\left[\sup_{0 \leq t \leq T} \left|\tilde{M}_t\left(\phi\right)\right|^{2+\varepsilon'}\right] &\leq K \mathbb{E}\left[\left\langle\left\langle \tilde{M}_t\left(\phi\right) \right\rangle\right\rangle_T^{1+\varepsilon'/2}\right] \\ &\leq K \mathbb{E}\left[\sup_{0 \leq t \leq T} \left\langle 1, \tilde{X}_t \right\rangle^{1+\varepsilon'/2}\right] \\ &\leq K \mathbb{E}\left[1 + \sup_{0 \leq t \leq T} \left\langle 1, \tilde{X}_t \right\rangle^{2}\right] \\ &\leq K, \end{aligned} \tag{62}$$

which suffices for this purpose. Combining these estimates shows that the limit $\mathbb{Y}_t$ of $\tilde{\mathbb{Y}}_t$, by choosing a subsequence if necessary, coincides with $X + \mathbb{F}\delta_0$, where $\left(X, \mathbb{F}\right)$ is a weak solution.

The estimate (61) is necessary because the coefficients $u$, $R$, and $\sigma$ are discontinuous at the node and there is a singular part $\mathbb{F}\delta_0$ at the outlet. Therefore, the functions $g \in \left\{u \partial\phi / \partial x, R\phi, \sigma^2\phi^2\right\}$ are continuous on each edge but may be discontinuous at the nodes, implying that $\chi \to \left\langle g, \chi \right\rangle$ is not weakly continuous on $\mathcal{M}_+$. To circumvent this issue, we introduce, for each $\varepsilon \in \left(0, \min\limits_{1 \leq i \leq n+1} L_i / 2\right)$, a cutoff function $\chi_{\varepsilon} : \overline{\mathbb{X}} \to \left[0,1\right]$ that is continuous, vanishes on $U_{\varepsilon/2}$, and equals $1$ outside $U_{\varepsilon}$; on each upstream edge it is taken near $x_i = 0$, and on the downstream edge near both ends $x_1 = 0$ and $x_1 = L_1$. Set $g_{\varepsilon} := \chi_{\varepsilon} g$, which vanishes near the node and is continuous on $\overline{\mathbb{X}}$. Since $g_{\varepsilon}$ also vanishes at $x_1 = 0$, we obtain $\left\langle g_{\varepsilon}, \mathbb{Y}_s \right\rangle = \left\langle g_{\varepsilon}, X_s \right\rangle$. Consequently, $\mathbb{Y} \to \int_0^t \left\langle g_{\varepsilon}, \mathbb{Y}_s \right\rangle \mathrm{d}s$ is a mapping on $C\left(\left[0,T\right], \mathcal{M}_+\left(\overline{\mathbb{X}}\right)\right)$. Moreover, by (61), we obtain

$$\mathbb{E}\left[\left|\int_0^t \left\langle g - g_{\varepsilon}, \tilde{X}_s \right\rangle \mathrm{d}s\right|\right] \leq 2\left\|g\right\|_{\infty} \mathbb{E}\left[\int_0^t \left\langle \mathbb{I}\left(U_{\varepsilon}\right), \tilde{X}_s \right\rangle \mathrm{d}s\right] \leq K\left(h + \varepsilon\right). \tag{63}$$

Since $U_\varepsilon \diagdown \{0\}$ ($\{0\}$ here means $x_1 = 0$) is open and $\tilde{\mathbb{Y}}_s\left(U_\varepsilon \diagdown \{0\}\right) \le \left\langle \mathbb{I}\left(U_\varepsilon\right), \tilde{X}_s \right\rangle$, the Portmanteau theorem (Theorem 13.16(iv) in Klenke (2020)) and Fatou’s lemma (Theorem 4.21 in Klenke (2020)) yield $\mathbb{E}\left[\int_0^t X_s\left(U_\varepsilon \diagdown \{0\}\right)\mathrm{d}s\right] \le K\varepsilon$. More specifically, first, by Skorohod’s coupling (Theorem 5.31 in Kallenberg (2021)), we may assume, along the subsequence considered, that $\mathbb{Y} \to \mathbb{Y}$ a.s. in $C\left([0,T], \mathcal{M}_+\left(\bar{\mathbb{X}}\right)\right)$; in particular, for all $s \in [0,T]$ a.s., $\mathbb{Y}_s \to \mathbb{Y}_s$ weakly. Here, what is required is almost sure convergence, not convergence in law. Second, since $\mathbb{Y}_s = X_s$ on $\bar{\mathbb{X}} \diagdown \{0\}$, the Portmanteau theorem applied to the open set $U_\varepsilon \diagdown \{0\}$ gives

$$
\begin{aligned}
\mathbb{E}\left[\int_0^t X_s\left(U_\varepsilon \diagdown \{0\}\right)\mathrm{d}s\right] &\le \mathbb{E}\left[\int_0^t \liminf_{J \to +\infty} \tilde{\mathbb{Y}}_s\left(U_\varepsilon \diagdown \{0\}\right)\mathrm{d}s\right] \\
&\le \liminf_{J \to +\infty} \mathbb{E}\left[\int_0^t \tilde{\mathbb{Y}}_s\left(U_\varepsilon \diagdown \{0\}\right)\mathrm{d}s\right] \\
&\le \liminf_{J \to +\infty} \mathbb{E}\left[\int_0^t \left\langle \mathbb{I}\left(U_\varepsilon\right), \tilde{X}_s \right\rangle \mathrm{d}s\right] \\
&\le \liminf_{J \to +\infty} K\left(h + \varepsilon\right) \\
&= K\varepsilon.
\end{aligned}
\tag{64}
$$

Letting first $J \to +\infty$ and then $\varepsilon \to 0$, the drift terms in (47) and the compensator $\int_0^t \left\langle \sigma_s^2 \phi^2, \tilde{X}_s \right\rangle \mathrm{d}s$ converge to the corresponding terms in (11)-(12), respectively. Combining this with (59)-(61) and the uniform integrability (62), we can pass to the limit in

$$
\mathbb{E}\left[\left(\tilde{M}_t(\phi) - \tilde{M}_s(\phi)\right)\mathfrak{M}\right] = 0 \text{ and } \mathbb{E}\left[\left(\left(\tilde{M}_t(\phi)\right)^2 - \left(\tilde{M}_s(\phi)\right)^2 - \int_s^t \left\langle \sigma_r^2 \phi^2, \tilde{X}_r \right\rangle \mathrm{d}s\right)\mathfrak{M}\right] = 0 \tag{65}
$$

for any $0 \le s < t \le T$ and any bounded and continuous functional $\mathfrak{M}$ of $\left(\mathbb{Y}_r\right)_{0 \le r \le s}$, which is the standard argument (e.g., Chapter 1 in Etheridge (2000)). This completes the proof of the existence part of **Proposition 1(a)**; the uniqueness in law is proven in **Proof of Proposition 2(c)**.

**Proof for part (b)**

**(b-1) Guessing the form**

We derive (13) by the methods of characteristics. Choose any weak solution $\left(X, \mathbb{F}\right)$, nonnegative $\phi \in C_{b,\mathbb{X}}^{\infty}$, and $t \in [0,T]$. For any mappings $\mu : [0,T] \to \mathbb{R}$ and $\vartheta : [0,T] \times \mathbb{X} \to \mathbb{R}$, the latter being continuous at the node, Itô’s formula formally gives

$$
\begin{aligned}
\mathrm{d}\left(e^{-\mu_t - \langle \vartheta_t, X_t \rangle}\right) = {} & e^{-\mu_t - \langle \vartheta_t, X_t \rangle} \left\{
\begin{aligned}
& -\left(\left\langle \frac{\partial \vartheta_t}{\partial t} - u_t \frac{\partial \vartheta_t}{\partial x} - R_t \vartheta_t - \frac{1}{2}\sigma_t^2 \vartheta_t^2, X_t \right\rangle + \left(\frac{\partial \mu_t}{\partial t} + \left\langle f_t \vartheta_t, \mathrm{d}x \right\rangle\right)\right)\mathrm{d}t \\
& + \vartheta_{1,t}(0)\,\mathrm{d}\mathbb{F}_t
\end{aligned}
\right\} \\
& - e^{-\mu_t - \langle \vartheta_t, X_t \rangle}\,\mathrm{d}\left(\mathrm{Mar}\right),
\end{aligned}
\tag{66}
$$

where “Mar” is a martingale. If the first term on the right-hand side of (66) (terms involving $\mathrm{d}t$ and $\mathrm{d}\mathbb{F}_t$) vanishes, both $\vartheta$ and $\mu$ are nonnegative, all spatial integrals in (66) exist, $\vartheta_{1,t}(0)=0$, and $\mu_T=0$ and $\vartheta_{i,T}\equiv\phi$, then we obtain

$$\mathbb{E}\left[\exp\left(-\mu_T-\left\langle\vartheta_T,X_T\right\rangle\right)\middle|\mathcal{F}_t\right]=\mathbb{E}\left[\exp\left(-\left\langle\phi,X_T\right\rangle\right)\middle|\mathcal{F}_t\right]=\exp\left(-\mu_t-\left\langle\vartheta_t,X_t\right\rangle\right). \tag{67}$$

Because a bounded local martingale is a true martingale, this implies that the formula (13) holds true if we can find a suitable couple $(\mu,\vartheta)$.

The drift of the right-hand side of (66) vanishes if

$$\frac{\partial\vartheta_{i,t}}{\partial t}-u_{i,t}\frac{\partial\vartheta_{i,t}}{\partial x}-R_{i,t}\vartheta_{i,t}-\frac{1}{2}\sigma_{i,t}^2\vartheta_{i,t}^2=0,\quad 0\le t<T,\quad i=1,2,...,n+1 \tag{68}$$

and

$$\frac{\partial\mu_t}{\partial t}+\left\langle f_t\vartheta_t,\mathrm{d}x\right\rangle=0,\quad 0\le t<T \tag{69}$$

along with the continuity of $\vartheta_{i,t}$ at the node, $\vartheta_{1,t}(0)=0$, and the terminal conditions $\mu_T=0$ and $\vartheta_{i,T}\equiv\phi$. The equation (68) is explicitly solvable by the method of characteristics from downstream to upstream. Indeed, fix $t\in[0,T)$ and $x_1\in\Omega_1$, and consider the characteristic curve $y_s=x_1-z_{1,t,s}$ ($t\le s\le T$). By (68), $g_s=\vartheta_{1,s}(y_s)$ satisfies the Bernoulli-type ordinary differential equation $\dfrac{\mathrm{d}g_s}{\mathrm{d}s}=R_{1,s}g_s+\dfrac{1}{2}\sigma_{1,s}^2g_s^2$. If $x_1>z_{1,t,T}$, the curve stays in $\Omega_1$ up to time $T$, and $g_T=\phi_1(x_1-z_{1,t,T})\ge 0$. If $g_T=0$, then $g\equiv 0$. Otherwise, $h_s=1/g_s$ solves the linear equation $\dfrac{\mathrm{d}h_s}{\mathrm{d}s}=-R_{1,s}h_s-\dfrac{1}{2}\sigma_{1,s}^2$, which yields

$$g_t=\phi_1\left(x_1-z_{1,t,T}\right)e^{-\int_t^T R_{1,s}\mathrm{d}s}\left(1+\phi_1\left(x_1-z_{1,t,T}\right)\int_t^T\frac{\sigma_{1,s}^2}{2}e^{-\int_s^T R_{1,v}\mathrm{d}v}\mathrm{d}s\right)^{-1}. \tag{70}$$

This is the second case of (15). If $x_1\le z_{1,t,T}$, the curve reaches the outlet before time $T$, after which the corresponding mass has left the domain; hence, $\vartheta_{1,t}(x_1)=0$, which is the first case of (15). Having derived $\vartheta_{1,t}$, we can find $\vartheta_{i,t}$ in each upstream edge in the same way. If $x_i>z_{i,t,T}$, the curve stays in $\Omega_i$ up to time $T$, yielding the second case of (16). Otherwise, it reaches the node at time $\theta_{i,t,T}$, where the internal boundary condition $\vartheta_{i,t}(0)=\vartheta_{1,t}(L_1)$ gives $g_{\theta_{i,t,T}}=\vartheta_{1,\theta_{i,t,T}}(L_1)$, and solving the same equation on $[t,\theta_{i,t,T}]$ yields the first case of (16).

Clearly, all $\vartheta_{i,t}$ are bounded and nonnegative. This implies that $\mu_t$, which is given by (14), is bounded and nonnegative due to **Assumption 1**. Moreover, by construction, the couple $(\mu,\vartheta)$ constructed above is the unique solution along characteristics to (68)-(69) with the above conditions. This suggests that (13) with (14)-(16) holds true. In the rest of the proof, we verify it rigorously for the solution constructed in **part (a)**; then, by the uniqueness in law (**Proposition 2(c)**), it holds true for any weak solution.

**(b-2) Finite-dimensional system**

The strategy is similar to that in **part (b-1)**, but here we deal with a semidiscrete system. Choose any nonnegative $\phi \in C_{b,\mathbb{X}}^{\infty}$ and $t \in [0,T]$. For any cellwise coefficients $\tilde{\vartheta}_{i,t}^{(j)}$ such that $\tilde{\vartheta}_{i,t}^{(0)} = \tilde{\vartheta}_{1,t}^{(J)}$ ($i = 2,3,...,n+1$) and $\tilde{\vartheta}_{1,t}^{(0)} = 0$ and a time-dependent coefficient $\tilde{\mu}$, Itô’s formula gives

$$
\begin{aligned}
\mathrm{d}\left(e^{-\tilde{\mu}_t - \langle \tilde{\vartheta}_t, \tilde{X}_t \rangle}\right) = {} & e^{-\tilde{\mu}_t - \langle \tilde{\vartheta}_t, \tilde{X}_t \rangle} \left\{ \begin{aligned} & -\left( \left\langle \frac{\mathrm{d}\tilde{\vartheta}_t}{\mathrm{d}t} - u_t \frac{\Delta \tilde{\vartheta}_t}{\Delta x} - R_t \tilde{\vartheta}_t - \frac{1}{2}\sigma_t^2 \tilde{\vartheta}_t^2, \tilde{X}_t \right\rangle + \left( \frac{\partial \tilde{\mu}_t}{\partial t} + \left\langle f_t \tilde{\vartheta}_t, \mathrm{d}x \right\rangle \right) \right) \mathrm{d}t \\ & + \left( \underbrace{u_{1,t} \tilde{\vartheta}_{1,t}^{(0)} X_{1,t}^{(1)}}_{=0} - \sum_{i=2}^{n+1} u_{i,t} \left( \underbrace{\tilde{\vartheta}_{1,t}^{(J)} - \tilde{\vartheta}_{i,t}^{(0)}}_{=0} \right) X_{i,t}^{(1)} \right) \mathrm{d}t \end{aligned} \right\} \\
& - e^{-\tilde{\mu}_t - \langle \tilde{\vartheta}_t, \tilde{X}_t \rangle} \mathrm{d}(\mathrm{Mar}),
\end{aligned}
\tag{71}
$$

where “Mar” is a martingale, and we used the shorthand notation

$$
\left\langle u_t \frac{\Delta \tilde{\vartheta}_t}{\Delta x}, \tilde{X}_t \right\rangle = h_i \sum_{i=1}^{n+1} u_{i,t} \sum_{j=1}^{J} \frac{\tilde{\vartheta}_{i,t}^{(j)} - \tilde{\vartheta}_{i,t}^{(j-1)}}{h_i} X_{i,t}^{(j)}. \tag{72}
$$

If the first term on the right-hand side of (71) (terms involving $\mathrm{d}t$) vanishes, both $\tilde{\vartheta}$ and $\tilde{\mu}$ are bounded and nonnegative, $\tilde{\mu}_T = 0$, and $\tilde{\vartheta}_{i,T}^{(j)} \equiv \phi(x_{i,j})$, then, we obtain

$$
\mathbb{E}\left[ \exp\left( -\tilde{\mu}_T - \left\langle \tilde{\vartheta}_T, \tilde{X}_T \right\rangle \right) \middle| \mathcal{F}_t \right] = \mathbb{E}\left[ \exp\left( -\left\langle \phi, \tilde{X}_T \right\rangle \right) \middle| \mathcal{F}_t \right] = \exp\left( -\tilde{\mu}_t - \left\langle \tilde{\vartheta}_t, \tilde{X}_t \right\rangle \right). \tag{73}
$$

Because a bounded local martingale is a true martingale, this implies that the formula (73) holds true if we can find a suitable couple $(\tilde{\mu}, \tilde{\vartheta})$.

The drift of the right-hand side of (71) vanishes if

$$
\frac{\mathrm{d}\tilde{\vartheta}_{i,t}^{(j)}}{\mathrm{d}t} - u_{i,t} \frac{\tilde{\vartheta}_{i,t}^{(j)} - \tilde{\vartheta}_{i,t}^{(j-1)}}{h_i} - R_{i,t} \tilde{\vartheta}_{i,t}^{(j)} - \frac{1}{2}\sigma_{i,t}^2 \left( \tilde{\vartheta}_{i,t}^{(j)} \right)^2 = 0, \quad 0 \le t < T, \quad i = 1,2,...,n+1, \quad j = 1,2,...,J \tag{74}
$$

and

$$
\frac{\mathrm{d}\tilde{\mu}_t}{\mathrm{d}t} + \left\langle f_t \tilde{\vartheta}_t, \mathrm{d}x \right\rangle = 0, \quad 0 \le t < T. \tag{75}
$$

The system (74) can be solved from downstream to upstream at each edge by following the procedure of Proof of Proposition 1 in Yoshioka (2026a), yielding that each $\tilde{\vartheta}_{i,t}^{(j)}$ is determined uniquely from (74) and satisfies the uniform bound $0 \le \tilde{\vartheta}_{i,t}^{(j)} \le \|\phi\|_{\infty}$. Then, we can find $\tilde{\mu}_t$ from (75), which is nonnegative and bounded as $0 \le \tilde{\mu}_t \le T \|\phi\|_{\infty} \|f\|_{\infty} \sum_{i=1}^{n+1} L_i$. Following Step 1 in Proof of Proposition 4 in Yoshioka (2026a), we have that the total variation of $\tilde{\vartheta}_{i,t}^{(j)}$ is bounded in each edge irrespective of $J$, i.e.,

$$\sum_{j=1}^{J}\sum_{i=1}^{n+1}\left|\tilde{\vartheta}_{i,t}^{(j)}-\tilde{\vartheta}_{i,t}^{(j-1)}\right|\le K,\quad J\in\mathbb{N}. \tag{76}$$

Here, for the upstream edges $i=2,3,...,n+1$, (76) also requires that the total variation in time of the boundary value $\tilde{\vartheta}_{i,t}^{(0)}=\tilde{\vartheta}_{1,t}^{(J)}$ over $[0,T]$ be bounded uniformly in $J$; this bound is obtained through an argument analogous to that in the latter part of Step 1 in Proof of Proposition 4 in Yoshioka (2026a).

For later use in **part (b-3)**, note that if $\phi$ vanishes in a neighborhood of $x_1=0$, then the differences $d_{i,t}^{(j)}:=\tilde{\vartheta}_{i,t}^{(j)}-\tilde{\vartheta}_{i,t}^{(j-1)}$ satisfy, by (74), a linear system with the nonnegative damping coefficient $R_{i,t}+\frac{1}{2}\sigma_{i,t}^{2}\left(\tilde{\vartheta}_{i,t}^{(j)}+\tilde{\vartheta}_{i,t}^{(j-1)}\right)$. The terminal values satisfy $\left|d_{i,T}^{(j)}\right|\le\left\|\frac{\partial\phi}{\partial x}\right\|_{\infty}\left(h_1+h_i\right)$ by the mean value theorem, and the discrete maximum principle analogous to that used in Proof of Proposition 1 in Yoshioka (2026a) propagates backward in time. By the assumption about $\phi$, we have $d_{1,T}^{(1)}=\phi_1\left(x_{1,1}\right)=\phi_1\left(h_1/2\right)=0$ for a sufficiently large $J$, and consequently, we obtain

$$\left|\tilde{\vartheta}_{i,t}^{(j)}-\tilde{\vartheta}_{i,t}^{(j-1)}\right|\le Kh_i \quad\text{and}\quad \left|\frac{\mathrm{d}\tilde{\vartheta}_{i,t}^{(j)}}{\mathrm{d}t}\right|\le K, \tag{77}$$

where the bound for the first estimate depends on $u_{1,t}/u_{i,t}$ and the second estimate follows from the first one and (74).

**(b-3) Convergence**

We first assume that $\phi$ vanishes in a neighborhood of $x_1=0$ and remove this restriction at the end. Under this assumption, (77) holds true.

First, on each edge, we extend $\tilde{\vartheta}_t$ to a function on $\overline{\mathbb{X}}$ that is linear in $x_i$ between neighboring cell centers, takes the value $\tilde{\vartheta}_{i,t}^{(0)}$ at $x_i=0$, and is constant near $x_i=L_i$ (we still use $\tilde{\vartheta}_t$ for this function). By the uniform bound $0\le\tilde{\vartheta}_{i,t}\le\|\phi\|_{\infty}$ and (77), the family $\left\{\tilde{\vartheta}\right\}_{J\in\mathbb{N}}$ is uniformly bounded and equicontinuous on $[0,T]\times\overline{\mathbb{X}}$. Hence, by the Arzelà-Ascoli theorem (Theorem 21.39 in Klenke (2020)), a subsequence converges uniformly on $[0,T]\times\overline{\mathbb{X}}$ to a continuous function $\vartheta$ satisfying $0\le\vartheta_{i,t}\le\|\phi\|_{\infty}$ and $\vartheta_{1,t}(0)=0$.

Second, we identify the limit. Because the system (74) is solved from downstream to upstream, for the downstream edge, the limit satisfies (68) with $i=1$ along with the corresponding boundary and terminal conditions and hence is given by (15) (Step 1 in Proof of Proposition 4 in Yoshioka (2026a)). Since the solution along characteristics is unique, the whole sequence converges. Particularly, $\tilde{\vartheta}_{1,t}\left(x_{i,J}\right)\to\vartheta_{1,t}\left(L_1\right)$ uniformly in $t\in[0,T]$. With this boundary value, the same procedure applies to all the upstream edges, yielding (16). Moreover, $\tilde{\mu}_t\to\mu_t$ by (75) and the uniform convergence of $\tilde{\vartheta}$.

Third, we pass to the limit in (73). On the Skorohod coupling in **part (a-3)**, we have $\tilde{\mathbb{Y}}_t \to \mathbb{Y}_t$ weakly for all $t \in [0,T]$ a.s. Because $\vartheta_t$ is continuous on $\overline{\mathbb{X}}$ and $\vartheta_{1,t}(0) = 0$, we get $\langle \vartheta_t, \tilde{X}_t \rangle = \langle \vartheta_t, \tilde{\mathbb{Y}}_t \rangle \to \langle \vartheta_t, \mathbb{Y}_t \rangle = \langle \vartheta_t, X_t \rangle$, and hence

$$\left| \langle \tilde{\vartheta}_t, \tilde{X}_t \rangle - \langle \vartheta_t, X_t \rangle \right| \le \sup_{x \in \overline{\mathbb{X}}} \left| \tilde{\vartheta}_t(x) - \vartheta_t(x)) \right| \langle 1, \tilde{X}_t \rangle + \left| \langle \tilde{\vartheta}_t, \tilde{X}_t - X_t \rangle \right| \to 0. \tag{78}$$

Similarly, we have $\langle \phi, \tilde{X}_T \rangle \to \langle \phi, X_T \rangle$ because $\phi$ vanishes near $x_1 = 0$. Therefore, multiplying (73) by any bounded continuous functional $\mathfrak{M}$ of $(\mathbb{Y}_r)_{0 \le r \le t}$ and taking expectations, the dominated convergence theorem (Corollary 6.26 in Klenke (2020)) yields

$$\mathbb{E}\left[ \exp\left( -\langle \phi, X_T \rangle \right) \mathfrak{M} \right] = \mathbb{E}\left[ \exp\left( -\mu_t - \langle \vartheta_t, X_t \rangle \right) \mathfrak{M} \right], \tag{79}$$

which is (13) for the solution constructed in **part (a)** with respect to the filtration generated by $(X, \mathbb{F})$.

Finally, for general nonnegative $\phi \in C_{b,\mathbb{X}}^{\infty}$, set $\phi^k := \phi \chi_k$, where $\chi_k \in C(\overline{\mathbb{X}})$ vanishes near $x_1 = 0$ and increases to 1 on $\overline{\mathbb{X}} \setminus \{0\}$ as $k \to +\infty$. Since $X_T(\{0\}) = 0$, the monotone convergence theorem (Theorem 4.20 in Klenke (2020)) gives $\langle \phi^k, X_T \rangle \to \langle \phi, X_T \rangle$. Moreover, the explicit formulas (15)-(16) show that the corresponding $\vartheta_t^k$ and $\mu_t^k$ converge pointwise to $\vartheta_t$ and $\mu_t$, respectively, with $0 \le \vartheta_t^k \le \|\phi\|_{\infty}$. Hence, (13) for general $\phi$ follows from that for $\phi^k$ by the dominated convergence theorem for conditional expectations. By the uniqueness in law (**Proposition 2(c)**), (13) holds true for any weak solution.

Moreover, (13) extends to any bounded nonnegative Borel function $\phi$ on $\overline{\mathbb{X}}$. Indeed, $\vartheta_t$ in (15)-(16) depends on $\phi$ only through its value at a single point determined by the characteristic curve passing through $x$, and $\mu_t$ is an integral of $\vartheta$. Hence, if (13) holds true for a uniformly bounded sequence $\phi^n \ge 0$ converging pointwise to $\phi$, then it also holds true for $\phi$ by the dominated convergence theorem. Since (13) holds true for nonnegative continuous functions on $\overline{\mathbb{X}}$ by uniform approximation with elements of $C_{b,\mathbb{X}}^{\infty}$ and since the bounded Borel functions are obtained from the continuous functions by repeated bounded pointwise limits, (13) holds for any bounded nonnegative Borel function $\phi$.

□

***Lemma A1.*** *The inequality (61) holds true.*

***Proof of Lemma A1.***

Taking expectations in (43)-(45), the martingale terms vanish due to (49) and (52), and $p_{i,t}^{(j)} = \mathbb{E}\left[ h_i X_{i,t}^{(j)} \right]$ solves the forward equation

$$\frac{\mathrm{d}p_{i,t}^{(j)}}{\mathrm{d}t} = \frac{u_{i,t}}{h_i} p_{i,t}^{(j+1)} - \left( \frac{u_{i,t}}{h_i} + R_{i,t} \right) p_{i,t}^{(j)} + h_i f_{i,t}\left(x_{i,j}\right) + \begin{cases} \sum_{k=2}^{n+1} \frac{u_{k,t}}{h_k} p_{k,t}^{(1)} & (i=1, j=J) \\ 0 & (\text{otherwise}) \end{cases} \tag{80}$$

of a finite-state Markov chain on the cells that jumps one cell downstream at the transition rate $u_{i,t}/h_i$ (around the node, transitions are from $x_{i,1}$ ($i \ge 2$) to $x_{1,J}$, which conserves mass by (45)) and is killed at rate $R_{i,t}$, and mass enters through the initial condition $\tilde{X}_0$ and the shedding rate $f$.

The idea here is to follow the movement of a single unit of eDNA mass in the network domain. Let $Z$ denote the Markov chain on the cells introduced above and let $\mathbb{P}_{(i,j),r}$ denote its law when it starts from the cell $\omega_{i,j}$ at time $r$. The chain is killed at the rate $R_{i,t}$ and leaves the domain through the outlet. Every unit of mass, whether it is in the cell $\omega_{i,j}$ at time $0$ or is shed there at some time $r \le s$, moves through the cells as an independent copy of $Z$. Because the forward equation (80) is linear, the expected mass in $U_\varepsilon$ at time $s$ is the sum of the contributions of all these units; each unit contributes to the probability that it is in a cell whose center lies in $U_\varepsilon$ at time $s$, weighted by the mass released at its starting cell and starting time, i.e., the initial mass $h_i X_{i,0}^{(j)}$ for $r = 0$ and the shedding rate $h_i f_{i,r}\left(x_{i,j}\right)$ for $r > 0$:

$$\mathbb{E}\left[\left\langle \mathbb{I}(U_\varepsilon), \tilde{X}_s \right\rangle\right] = \sum_{i=1}^{n+1}\sum_{j=1}^{J} h_i X_{i,0}^{(j)} \mathbb{P}_{(i,j),0}\left(\{Z_s \in U_\varepsilon\}\right) + \int_0^s \sum_{i=1}^{n+1}\sum_{j=1}^{J} h_i f_{i,r}\left(x_{i,j}\right) \mathbb{P}_{(i,j),r}\left(\{Z_s \in U_\varepsilon\}\right) \mathrm{d}r, \tag{81}$$

where $\{Z_s \in U_\varepsilon\}$ means that the chain has neither been killed nor left the domain by time $s$ and that its cell at time $s$ is included in $U_\varepsilon$. Integrating over $s$ turns each of these probabilities into the expected time that the corresponding unit spends in $U_\varepsilon$; that is, the expected occupation time. Since mass is only transported downstream on the tree, the chain never returns to a cell it has left; hence, it visits each cell at most once, with a mean holding time of at most $h_i / \min\limits_{0 \le t \le T, 1 \le i \le n+1} u_{i,t}$, and the neighborhood of a node or of the outlet meets at most $1 + \varepsilon h_i^{-1}$ cells on at most two edges along any path of the Markov chain. Killing of the chain at the rate $R_{i,t}$ only shortens the occupation times and is therefore ignored below. Hence, the expected occupation time of the chain in $U_\varepsilon$ is bounded from above by (evaluated once (downstream-end) for an upstream edge and twice (upstream- and downstream-ends) for the downstream edge)

$$\underbrace{\frac{h_i}{u_{i,t}}\left(1 + \frac{\varepsilon}{h_i}\right)}_{\text{Upstream edge}} + \underbrace{2 \times \frac{h_1}{u_{1,t}}\left(1 + \frac{\varepsilon}{h_1}\right)}_{\text{Downstream edge}} \le \frac{3(h + \varepsilon)}{\min\limits_{0 \le t \le T, 1 \le i \le n+1} u_{i,t}} \le K(h + \varepsilon). \tag{82}$$

Then, we obtain the desired estimate

$$\mathbb{E}\left[\int_0^t \left\langle \mathbb{I}(U_\varepsilon), \tilde{X}_s \right\rangle \mathrm{d}s\right] \le K(h + \varepsilon)\left(\left\langle 1, \tilde{X}_0 \right\rangle + \int_0^T \left\langle f_s, \mathrm{d}x \right\rangle \mathrm{d}s\right) \le K(h + \varepsilon). \tag{83}$$

□

### ***Proof of Proposition 2***

We first prove **part (b)** and then **part (a)** because the latter is the case $F_t \equiv 0$ in the former.

**Proof for part (b)**

We first prove the existence part. Let $(X, \mathbb{F})$ be any weak solution to the SPDE (1), whose existence is ensured by **Proposition 1(a)**, and define $\Psi_{1,t}(y_1)$ through (17). By approximating the indicator function of the moving interval $[y_1 - U_{1,t}, L_1]$ by test functions in $C_{b,\mathbb{X}}^{\infty}$ as in the proof of Theorem 1.3 in Xiong (2013b), the martingale problem (11)-(12) shows that the martingale parts of $\Psi_{1,t}(y_1)$ and $\Psi_{1,t}(y_1')$ have quadratic covariation $\sigma_{1,t}^2 \Psi_{1,t}\left(\max\{y_1, y_1'\}\right)\mathrm{d}t$. Hence, constructing the white noise $W_1(\mathrm{d}t, \mathrm{d}a)$ indexed by $a$ via the martingale representation theorem on an extended probability space if necessary (e.g., Theorem III-6 in El Karoui and Méléard (1990); see also the proof of Theorem 1.3 in Xiong (2013b)), we obtain a weak solution to the SDE (19).

Conditionally on the solutions on the upstream edges, which are independent of the white noise $W_1$ (this can be chosen to be independent from the white noises $W_i$ for the upstream edges), the cumulative inflow $F_t$ is a given nondecreasing càdlàg function. Since the shedding rate $f$ is nonnegative, the decay term vanishes when $\Psi_{1,t}(y_1) = 0$, and $\mathrm{d}F_t \geq 0$, the solution remains nonnegative, so the square-root coefficient is well-defined. The solution is càdlàg, with jumps occurring only at the jump times of $F_t$ and having the same sizes as those of $F_t$.

Note that the solution is compatible with the input $(F, W_1)$ in the sense of Definition 3.1 in Kurtz (2007) because the coupling between the edges is one-way from upstream to downstream and $W_1$ is independent of the white noise on the upstream edges. Hence, Theorem 3.14 in Kurtz (2007), combined with the pathwise uniqueness shown below, yields the existence of a unique strong solution.

Second, we prove the uniqueness part. If there are two solutions $\Psi_{1,1,t}$ and $\Psi_{1,2,t}$, then the difference $\Delta_t = \Psi_{1,1,t} - \Psi_{1,2,t}$ satisfies

$$\mathrm{d}\Delta_t(y_1) = -R_{1,t}\Delta_t \mathrm{d}t + \sigma_{1,t}\int_{\Psi_{1,2,t-}(y_1)}^{\Psi_{1,1,t-}(y_1)} W_1(\mathrm{d}t, \mathrm{d}a), \quad t \in (s_{1,y}, \tau_{1,y}] \cap (0, T] \tag{84}$$

subject to $\Delta_{s_{1,y}}(y_1) = 0$. The quadratic variation satisfies $\mathrm{d}\left\langle\left\langle \Delta(y_1) \right\rangle\right\rangle_t = \sigma_{1,t}^2 \left|\Delta_t(y_1)\right| \mathrm{d}t$. Applying the approximation argument for the Hölder-continuous diffusion coefficient (Proof of Theorem 1 in Yamada and Watanabe (1971)) along with Gronwall’s inequality yields

$$\mathbb{E}\left[\left|\Delta_t(y_1)\right|\right] \leq K \int_{s_{1,y}}^{t} \mathbb{E}\left[\left|\Delta_s(y_1)\right|\right] \mathrm{d}s \rightarrow \left|\Delta_t(y_1)\right| = 0 \quad \text{a.s.}, \tag{85}$$

which, along with the càdlàg nature of $\Delta_t$, shows pathwise uniqueness.

**Proof for part (a)**

The proof is essentially the same as **Proof for part (b)** because formally $F_t \equiv 0$ in this case.

**Proof for part (c)**

Let $\left(X^k, \mathbb{F}^k\right)$, $k = 1, 2$, be two weak solutions, possibly defined on different probability spaces. By the above construction, the corresponding $\Psi^k$ are weak solutions to (18)-(19), and the pathwise uniqueness in **parts (a)-(b)**, together with Theorem 3.14 in Kurtz (2007), implies that the laws of $\left(\Psi^k_{i,\cdot}\left(y_i\right)\right)$ for all rational $y_i$ coincide; by the monotonicity in $y_i$, the laws of the whole families coincide. Since $X^k$ is recovered from $\Psi^k$ through (17), the laws of $X^1$ and $X^2$ coincide. This proves the uniqueness part of **Proposition 1(a)**.

□

***Proof of Proposition 3***

The statement follows from (23); here, we only check the case $n_m = 2$. First, applying **Proposition 1** on the interval $\left[t_1, t_2\right]$ with the terminal time $t_2$ and the terminal condition $\phi_2 \in C^{\infty}_{b,\mathbb{X}}$ yields

$$\mathbb{E}\left[ e^{-\left\langle \phi_2, X_{t_2} \right\rangle} \middle| \mathcal{F}_{t_1} \right] = \exp\left( -\mu^{(2)}_{t_1} - \left\langle \vartheta^{(2)}_{t_1}, X_{t_1} \right\rangle \right), \tag{86}$$

where $\vartheta^{(2)}$ is the solution to (15)-(16) on $\left[t_1, t_2\right]$ subject to the terminal condition $\vartheta^{(2)}_{t_2} = \phi_2$, and we set $\mu^{(2)}_{t_1} = \int_{t_1}^{t_2} \left\langle f_s \vartheta^{(2)}_s, \mathrm{d}x \right\rangle \mathrm{d}s$. Second, since $e^{-\left\langle \phi_1, X_{t_1} \right\rangle}$ is $\mathcal{F}_{t_1}$-measurable, the tower property of conditional expectations (Theorem 8.14(iv) in Klenke (2020)) gives

$$\begin{aligned}
\mathbb{E}\left[ e^{-\left\langle \phi_1, X_{t_1} \right\rangle - \left\langle \phi_2, X_{t_2} \right\rangle} \right] &= \mathbb{E}\left[ \mathbb{E}\left[ e^{-\left\langle \phi_1, X_{t_1} \right\rangle - \left\langle \phi_2, X_{t_2} \right\rangle} \middle| \mathcal{F}_{t_1} \right] \right] \\
&= \mathbb{E}\left[ e^{-\left\langle \phi_1, X_{t_1} \right\rangle} \mathbb{E}\left[ e^{\left\langle \phi_2, X_{t_2} \right\rangle} \middle| \mathcal{F}_{t_1} \right] \right] \\
&= e^{-\mu^{(2)}_{t_1}} \mathbb{E}\left[ e^{-\left\langle \phi_1 + \vartheta^{(2)}_{t_1}, X_{t_1} \right\rangle} \right].
\end{aligned} \tag{87}$$

Since $\phi_1 + \vartheta^{(2)}_{t_1} \geq 0$ is bounded, nonnegative, and Borel measurable, applying (13) extended above (**part (b) in Proof of Proposition 1**), along with **Proposition 1** on $\left[0, t_1\right]$ with the terminal time $t_1$ and the terminal condition $\phi_1 + \vartheta^{(2)}_{t_1}$, yields

$$\mathbb{E}\left[ e^{-\left\langle \phi_1, X_{t_1} \right\rangle - \left\langle \phi_2, X_{t_2} \right\rangle} \right] = \exp\left( -\mu^{(1)}_0 - \mu^{(2)}_{t_1} - \left\langle \vartheta^{(1)}_0, X_0 \right\rangle \right) = \exp\left( -\mu^{(1)}_0 - \mu^{(2)}_{t_1} \right), \tag{88}$$

where we used $X_0 \equiv 0$. Here, $\vartheta^{(1)}$ is the solution to (15)-(16) on $\left[0, t_1\right]$ subject to the terminal condition $\vartheta^{(1)}_{t_1} = \phi_1 + \vartheta^{(2)}_{t_1}$, and we set $\mu^{(1)}_0 = \int_0^{t_1} \left\langle f_s \vartheta^{(1)}_s, \mathrm{d}x \right\rangle \mathrm{d}s$. The case of more than two observation times is handled by repeating this procedure backward in time.

□

### ***Proof of Proposition 4***

We only give the proof for (a) because (b) follows in a simpler way where we do not have to take care about the lower bound of $w$. We first prove case $n_m = 1$ and then cases $n_m > 1$.

**Case** $n_m = 1$

We construct $\bar{\Phi}$ through an HJB equation. In the present case, for any $0 \le t < t_1$ and $g \in \mathcal{M}_+$, the HJB equation that governs $\Phi : [0, t_1] \times \mathcal{M}_+ \to \mathbb{R}$, called the value function, is given by (e.g., Section 5.2 in Ocello (2025))

$$\frac{\partial \Phi}{\partial t} + \sup_{\varphi} \left\{ \left\langle f_t, \delta\Phi \mathrm{d}x \right\rangle + \left\langle -u_t D_x \Phi + \left( -R_t + \sigma_t \varphi_t \right) \delta\Phi, g \right\rangle + \left\langle \frac{1}{2} \sigma_t^2 \delta^2 \Phi(x, x), \mathrm{d}x \right\rangle - \left\langle \frac{w}{2} \varphi_t^2, g \right\rangle \right\} = 0 \tag{89}$$

subject to the terminal condition $\Phi(t_1, g) = \langle \phi_1, g \rangle$ ($g \in \mathcal{M}_+$). Here, $\delta\Phi$ is the first-order flat derivative of $\Phi$ with respect to $g$, $\delta^2\Phi$ is its second-order version, and $D_x \Phi = \dfrac{\partial}{\partial x_i} \delta\Phi$ is the intrinsic derivative (e.g., Definitions 4.3 and 4.4 in Ocello (2025)), all of which are defined on each $\Omega_i$.

Second, we guess the solution of the following form:

$$\Phi(t, g) = \Gamma_t + \langle G_t, g \rangle, \quad 0 \le t \le t_1, \quad g \in \mathcal{M}_+, \tag{90}$$

where $\Gamma : [0, t_1] \to \mathbb{R}$ and $G : [0, t_1] \times \mathbb{X} \to \mathbb{R}$ satisfy the Riccati equations

$$\frac{\partial G_{i,t}}{\partial t} - u_{i,t} \frac{\partial G_{i,t}}{\partial x} - R_{i,t} G_{i,t} + \frac{1}{2w} \sigma_{i,t}^2 G_{i,t}^2 = 0, \quad 0 \le t < t_1, \quad i = 1, 2, ..., n+1 \tag{91}$$

and

$$\frac{\partial \Gamma_t}{\partial t} + \langle f_t G_t, \mathrm{d}x \rangle = 0, \quad 0 \le t < t_1 \tag{92}$$

along with the continuity of $G_{i,t}$ at the node, $G_{1,t}(0) = 0$, and the terminal conditions $\Gamma_{t_1} = 0$ and $G_{i,t_1} \equiv \phi_{1,i}$. As for (68)-(69), the system (91)-(92) is solved as

$$G_{1,t}(x_1) = \begin{cases} 0 & (x_1 \le z_{1,t,t_1}) \\ \phi_{1,1}(x_1 - z_{1,t,t_1}) e^{-\int_t^{t_1} R_{1,s} \mathrm{d}s} \left( 1 - \phi_{1,1}(x_1 - z_{1,t,t_1}) \int_t^{t_1} \dfrac{\sigma_{1,s}^2}{2w} e^{-\int_s^{t_1} R_{1,v} \mathrm{d}v} \mathrm{d}s \right)^{-1} & (x_1 > z_{1,t,t_1}) \end{cases} \tag{93}$$

and

$$G_{i,t}(x_i) = \begin{cases} G_{1,\theta_{i,t,t_1}}(L_1) e^{-\int_t^{\theta_{i,t,t_1}} R_{i,s} \mathrm{d}s} \left( 1 - G_{1,\theta_{i,t,t_1}}(L_1) \int_t^{\theta_{i,t,t_1}} \dfrac{\sigma_{i,s}^2}{2w} e^{-\int_s^{\theta_{i,t,t_1}} R_{i,v} \mathrm{d}v} \mathrm{d}s \right)^{-1} & (x_i \le z_{i,t,t_1}) \\ \phi_{1,i}(x_i - z_{i,t,t_1}) e^{-\int_t^{t_1} R_{i,s} \mathrm{d}s} \left( 1 - \phi_{1,i}(x_i - z_{i,t,t_1}) \int_t^{t_1} \dfrac{\sigma_{i,s}^2}{2w} e^{-\int_s^{t_1} R_{i,v} \mathrm{d}v} \mathrm{d}s \right)^{-1} & (x_i > z_{i,t,t_1}) \end{cases}. \tag{94}$$

Here, the assumption (31) ensures that all $G_{i,t}$ are nonnegative and bounded, and so $\Gamma$ does. As a byproduct, the maximizer $\varphi = \varphi^*$ in the “sup” of (89) is found explicitly as $\varphi_t^*(x) = \dfrac{\sigma_t}{w} G_t(x)$ ($x \in \mathbb{X}$), which does not depend on $g$.

Third, by (90), Itô’s formula shows that the following quantity is a martingale under $\mathbb{Q}$:

$$\Phi(t, X_t) - \Phi(0, X_0) - \int_0^t \left( \frac{\mathrm{d}\Gamma_s}{\mathrm{d}s} + \langle f_s G_s, \mathrm{d}x \rangle + \left\langle \frac{\partial G_s}{\partial s} - u_s \frac{\partial G_s}{\partial x} - R_s G_s + \sigma_s \varphi_s G_s, X_s \right\rangle \right) \mathrm{d}s \tag{95}$$

whose quadratic variation is given by $\int_0^t \langle \sigma_s^2 G_s^2, X_s \rangle \mathrm{d}s$, which is integrable under $\mathbb{Q}$. Here, in (95), terms proportional to $\mathbb{F}$ are absent due to $G_{1,t}(0) = 0$. Taking the expectation $\mathbb{E}_{\mathbb{Q}}$ of (95) along with the terminal condition $\Phi(t_1, g) = \langle \phi_1, g \rangle$ and (91)-(92) yields

$$\mathbb{E}_{\mathbb{Q}} \left[ \Phi(t_1, X_{t_1}) \right] = \Phi(0, X_0) + \mathbb{E}_{\mathbb{Q}} \left[ \int_0^{t_1} \left\langle -\frac{\sigma_s^2 G_s^2}{2w} + \sigma_s \varphi_s G_s, X_s \right\rangle \mathrm{d}s \right]. \tag{96}$$

Applying (95) to (96) yields, after some algebra,

$$\mathbb{E}_{\mathbb{Q}} \left[ \langle \phi_1, X_{t_1} \rangle \right] - \frac{w}{2} \mathbb{E}_{\mathbb{Q}} \left[ \int_0^{t_1} \langle \varphi_t^2, X_s \rangle \mathrm{d}s \right] - \Phi(0, X_0) = -\frac{w}{2} \mathbb{E}_{\mathbb{Q}} \left[ \int_0^{t_1} \left\langle \left( \varphi_s - \frac{\sigma_s}{w} G_s \right)^2, X_s \right\rangle \mathrm{d}s \right] \leq 0. \tag{97}$$

This inequality becomes an equality if and only if the last expectation vanishes, yielding $\varphi_t^*(X_t, x) = \sigma_t G_t(x) / w$.

Fourth, (90)-(94) suggest that

$$\bar{\Phi} = \Phi(0, X_0) = w \ln \left( \mathbb{E}_{\mathbb{P}} \left[ \exp \left( \left\langle \frac{\phi_1}{w}, X_{t_1} \right\rangle \right) \right] \right) \tag{98}$$

due to the Gibbs variational formula (Proposition 2.2(a) in Budhiraja and Dupuis (2019)). Here, by applying Itô’s formula to $\Gamma_t + \langle G_t, X_t \rangle$ under $\mathbb{P}$, the Radon-Nikodým derivative (26) with $\varphi = \varphi^*$ satisfies $\dfrac{\mathrm{d}\mathbb{Q}^*}{\mathrm{d}\mathbb{P}} = \exp \left( \dfrac{1}{w} \langle \phi_1, X_{t_1} \rangle - \dfrac{\bar{\Phi}}{w} \right)$ (this follows from the same argument as (103)-(104) with $n_m = 1$), i.e., $\mathbb{Q}^*$ is the maximizer in the Gibbs variational formula, which yields the equality.

**Cases** $n_m > 1$

The superscript “$m$” represents the quantity in the time interval $[t_{m-1}, t_m)$. The couple $\left( \Gamma_t^{(m)}, G_t^{(m)} \right)$ represents $(\Gamma_t, G_t)$ determined from the system (91)-(92) subject to the terminal conditions $G_{t_m}^{(m)} = \phi_m + G_{t_m}^{(m+1)}$ and $\Gamma_{t_m}^{(m)} = 0$, where we set $G_t^{(n_m+1)} \equiv 0$ and $\Gamma_t^{(n_m+1)} \equiv 0$. The assumption (31) ensures that all elements in the couples $\left( \Gamma_t^{(m)}, G_t^{(m)} \right)$ are nonnegative (denominators of $G_t^{(m)}$ are positive) and bounded. Additionally, we set $\varphi_t^{(m)}(X_t, x) = \sigma_t G_t^{(m)}(x) / w$.

With these preparations, we have

$$\sup_{\varphi} \mathbb{E}_{\mathbb{Q}}\left[\left. \left\langle \phi_{n_m}, X_{t_{n_m}} \right\rangle - \frac{w}{2}\int_{t_{n_m-1}}^{t_{n_m}} \left\langle \varphi_s^2, X_s \right\rangle \mathrm{d}s \right| \mathcal{F}_{t_{n_m-1}} \right] = \Gamma_{t_{n_m-1}}^{(n_m)} + \left\langle G_t^{(n_m)}, X_{t_{n_m-1}} \right\rangle, \tag{99}$$

where the optimal $\varphi$ is $\varphi^{(n_m)}$. In the same spirit, by the dynamic programming principle (Theorem 3.3.1 in Pham (2009)), we obtain

$$\begin{aligned}
& \sup_{\varphi} \mathbb{E}_{\mathbb{Q}}\left[\left. \left\langle \phi_{n_m}, X_{t_{n_m}} \right\rangle + \left\langle \phi_{n_m-1}, X_{t_{n_m-1}} \right\rangle - \frac{w}{2}\int_{t_{n_m-2}}^{t_{n_m}} \left\langle \varphi_s^2, X_s \right\rangle \mathrm{d}s \right| \mathcal{F}_{t_{n_m-2}} \right] \\
&= \sup_{\varphi} \mathbb{E}_{\mathbb{Q}}\left[\left. \left\langle \phi_{n_m-1}, X_{t_{n_m-1}} \right\rangle - \frac{w}{2}\int_{t_{n_m-2}}^{t_{n_m-1}} \left\langle \varphi_s^2, X_s \right\rangle \mathrm{d}s + \mathbb{E}_{\mathbb{Q}}\left[\left. \left\langle \phi_{n_m}, X_{t_{n_m}} \right\rangle - \frac{w}{2}\int_{t_{n_m-1}}^{t_{n_m}} \left\langle \varphi_s^2, X_s \right\rangle \mathrm{d}s \right| \mathcal{F}_{t_{n_m-1}} \right] \right| \mathcal{F}_{t_{n_m-2}} \right] \\
&= \sup_{\varphi} \mathbb{E}_{\mathbb{Q}}\left[\left. \left\langle \phi_{n_m-1}, X_{t_{n_m-1}} \right\rangle - \frac{w}{2}\int_{t_{n_m-2}}^{t_{n_m-1}} \left\langle \varphi_s^2, X_s \right\rangle \mathrm{d}s + \Gamma_{t_{n_m-1}}^{(n_m)} + \left\langle G_t^{(n_m)}, X_{t_{n_m-1}} \right\rangle \right| \mathcal{F}_{t_{n_m-2}} \right] \\
&= \sup_{\varphi} \mathbb{E}_{\mathbb{Q}}\left[\left. \left\langle \phi_{n_m-1} + G_t^{(n_m)}, X_{t_{n_m-1}} \right\rangle - \frac{w}{2}\int_{t_{n_m-2}}^{t_{n_m-1}} \left\langle \varphi_s^2, X_s \right\rangle \mathrm{d}s \right| \mathcal{F}_{t_{n_m-2}} \right] + \Gamma_{t_{n_m-1}}^{(n_m)} \\
&= \Gamma_{t_{n_m-1}}^{(n_m)} + \Gamma_{t_{n_m-2}}^{(n_m)} + \left\langle G_t^{(n_m-1)}, X_{t_{n_m-2}} \right\rangle,
\end{aligned}, \tag{100}$$

where the optimal $\varphi$ is $\varphi^{(n_m)}$ for $\left[t_{n_m-1}, t_{n_m}\right)$ and $\varphi^{(n_m-1)}$ for $\left[t_{n_m-2}, t_{n_m-1}\right)$. Iterating this procedure inductively yields

$$\bar{\Phi} = \sup_{\varphi} \mathbb{E}_{\mathbb{Q}}\left[ \sum_{m=1}^{n_m} \left\langle \phi_m, X_{t_m} \right\rangle - \frac{w}{2}\int_0^{t_{n_m}} \left\langle \varphi_s^2, X_s \right\rangle \mathrm{d}s \right] = \sum_{m=1}^{n_m} \Gamma_{t_m-1}^{(m)} + \left\langle G_t^{(1)}, X_0 \right\rangle = \sum_{m=1}^{n_m} \Gamma_{t_m-1}^{(m)}, \tag{101}$$

where $t_0 = 0$ and the optimal $\varphi$ is $\varphi^{(m)}$ for $\left[t_{m-1}, t_m\right)$ ($m = 1, 2, ..., n_m$). Then, we obtain the formula (32); as for **Proposition 3**,

$$\bar{\Phi} = \sum_{m=1}^{n_m} \Gamma_{t_m-1}^{(m)} = w \ln\left( \mathbb{E}_{\mathbb{P}}\left[ \exp\left( \sum_{m=1}^{n_m} \left\langle \frac{\phi_m}{w}, X_{t_m} \right\rangle \right) \right] \right). \tag{102}$$

For $t \in \left[t_{m-1}, t_m\right)$, we set $V_t = \sum_{k=m}^{n_m} \Gamma_t^{(k)} + \left\langle G_t^{(m)}, X_t \right\rangle$. Applying Itô's formula under $\mathbb{P}$ together with (91)-(92) and the boundary condition $G_{1,t}^{(m)}(0) = 0$, we obtain

$$\frac{1}{w}\mathrm{d}V_t = \int_{\mathbb{X}} \varphi_t^*(x) Q(\mathrm{d}t, \mathrm{d}x) - \frac{1}{2}\left\langle \left(\varphi_t^*\right)^2, X_t \right\rangle \mathrm{d}t \tag{103}$$

on each $\left[t_{m-1}, t_m\right)$. At each observation time $t_m$, the terminal conditions $\Gamma_{t_m}^{(m)} = 0$ and $G_{t_m}^{(m)} = \phi_m + G_{t_m}^{(m+1)}$ give $V_{t_m-} - V_{t_m} = \left\langle \phi_m, X_{t_m} \right\rangle$, where we set $V_{t_{n_m}} = 0$. Hence, we obtain $\left\langle \phi_m, X_{t_m} \right\rangle = V_{t_{m-1}} - V_{t_m} + \int_{t_{m-1}}^{t_m} \mathrm{d}V_s$. Summing this over $m$ yields $\sum_{m=1}^{n_m} \left\langle \phi_m, X_{t_m} \right\rangle = V_0 + \int_0^{t_{n_m}} \mathrm{d}V_s$ with $V_0 = \bar{\Phi}$ by (101). Consequently, the Radon–Nikodým derivative (26) with $\varphi = \varphi^*$ satisfies

$$\frac{\mathrm{d}\mathbb{Q}^*}{\mathrm{d}\mathbb{P}} = \exp\left( \frac{1}{w}\sum_{m=1}^{n_m} \left\langle \phi_m, X_{t_m} \right\rangle - \frac{\bar{\Phi}}{w} \right), \tag{104}$$

showing that $\mathbb{Q}^*$ is the maximizer in the Gibbs variational formula, which yields the equality.

# B. Auxiliary results

## B.1 Average concentration

Recall that $X_{i,t}$ is the eDNA mass per unit reach length and that the concentration is recovered as $C_{i,t} = X_{i,t} / A_{i,t}$ (**Section 2.2**). We give the explicit formulas for the average concentration $\bar{C}_{i,t}(x) = \mathbb{E}\left[C_{i,t}(x)\right]$ for the application case in **Section 4**. The governing system of the product $A_{i,t}\bar{C}_{i,t}$ is given by the noiseless counterpart ($\sigma_{i,t} \equiv 0$) of the SPDE (1) with constant decay ($R_i = R = const$), yielding the following result. First, for upstream edges ($i = 2,3$), we have the following formula, which is obtained by integrating the governing equation along the characteristic curves $\dfrac{\mathrm{d}x_{i,t}}{\mathrm{d}t} = -u_{i,t}$ considering the boundary condition $\bar{C}_{i,t}(L_i) = 0$ at the upstream-ends:

$$\bar{C}_{i,t}(x) = \frac{1}{A_{i,t}} \int_{\max\{t_0(x_i),0\}}^{t} e^{-R(t-s)} f_{i,s}\left(x_i + \int_s^t u_{i,r}\mathrm{d}r\right)\mathrm{d}s, \quad t \geq 0, \quad x_i \in \Omega_i \tag{105}$$

with $t_0(x_i) \in [0,t]$ being uniquely found from $\int_{t_0(x_i)}^{t} u_{i,r}\mathrm{d}r = L_i - x_i$ if $\int_0^t u_{i,r}\mathrm{d}r > L_i - x_i$ and $t_0(x_i) = 0$ otherwise. Second, for the downstream edge ($i = 1$), we have the following formula:

$$\bar{C}_{1,t}(x) = \frac{1}{A_{1,t}} \int_{\max\{t_0(x_1),0\}}^{t} e^{-R(t-s)} f_{1,s}\left(x_1 + \int_s^t u_{1,r}\mathrm{d}r\right)\mathrm{d}s + \mathbb{I}\left(t_0(x_1) > 0\right) \frac{A_{1,t_0}}{A_{1,t}} \bar{C}_{1,t_0(x_1)}(L_1) e^{-R(t-t_0(x_1))} \tag{106}$$

for $t \geq 0$ and $x_1 \in \Omega_1$, which is again obtained by integrating the governing equation along $\dfrac{\mathrm{d}x_{1,t}}{\mathrm{d}t} = -u_{1,t}$ considering the (internal) boundary condition (the deterministic version of (2))

$$\bar{C}_{1,t_0(x_1)}(L_1) = \frac{A_{2,t_0(x_1)} u_{2,t_0(x_1)}}{A_{1,t_0(x_1)} u_{1,t_0(x_1)}} \bar{C}_{2,t_0(x_1)}(0) + \frac{A_{3,t_0(x_1)} u_{3,t_0(x_1)}}{A_{1,t_0(x_1)} u_{1,t_0(x_1)}} \bar{C}_{3,t_0(x_1)}(0). \tag{107}$$

The least-squares error used in **Section 4** is given as follows:

$$\mathrm{Err} = \sqrt{\frac{1}{n_l n_m} \sum_{l,m}^{1} \left(C_{l,m} - \bar{C}_{l,m}\right)^2} \tag{108}$$

with $\bar{C}_{l,m} = \bar{C}_{i_l,t_m}\left(x^{(i)}\right)$, where $x^{(i)}$ is the location of St.*i*. The computed Err along with estimated parameter values of the shedding rate $f$ are presented for each value of $R$ in **Table 2**.

**Table 2** The computed Err along with estimated values of $f$ for each $R$

| | $R = 0.576$ (1/day) | $R = 1.392$ (1/day) | $R = 2.184$ (1/day) |
|---:|---:|---:|---:|
| Err (copies/mL) | 67.17 | 64.33 | 62.30 |
| $f_0$ (copies $m^2$ / (mL day)) | $242 \times 10^8$ | $322 \times 10^8$ | $406 \times 10^8$ |
| $t_f$ (day) | 11 | 13 | 14 |
| $p_2$ (-) | 0.45 | 0.43 | 0.41 |

## B.2 Variance scaling

We have the following formula for cumulant generating functions (e.g., Example 2.11 in Li (2022)): for any nonnegative $\phi \in C_{b,\mathbb{X}}^{\infty}$, $\xi > 0$, and $t \in [0, T]$,

$$-\ln\left(\mathbb{E}\left[\exp\left(-\xi\langle \phi, X_t \rangle\right)\right]\right) = \xi\mathbb{E}\left[\langle \phi, X_t \rangle\right] - \frac{\xi^2}{2}\mathbb{V}\left[\langle \phi, X_t \rangle\right] + O\left(\xi^3\right), \tag{109}$$

where $\mathbb{V}$ represents variance. Applying **Proposition 1(b)** to (109) along with the asymptotic expansion of $\vartheta_{i,t}$ for small $\xi > 0$ yields

$$\vartheta_{i,t} \sim \phi_i \xi - \sigma^2 \phi_i^2 \xi^2 + O\left(\xi^3\right) \tag{110}$$

up to multiplicative constants that are independent from $\phi$, $\xi$, and $\sigma^2$. If $\phi$ is a function with support width $\Lambda > 0$ and height $O\left(\Lambda^{-1}\right)$, then this asymptotic estimate along with the initial condition $X_0 \equiv 0$ and the formula (109) yields the desired estimate $\mathbb{V}\left[\langle \phi, X_t \rangle\right] \sim \sigma^2 / \Lambda$.

## B.3 Relative entropy of the worst-case models

For each $w$, $\overline{\Phi} = \overline{\Phi}(w)$ as a function of $w$ is the supremum of the functions $\mathbb{E}_{\mathbb{Q}}\left[\sum_{m=1}^{n_m} \langle \phi_m, X_{t_m} \rangle\right] - w\mathrm{REnt}_{t_{n_m}}(\mathbb{Q}, \mathbb{P})$, which are affine in $w$, and hence, $\overline{\Phi}$ is convex in $w$. Since the maximizer $\mathbb{Q}^*$ is unique by the equality condition in (97), the envelope theorem (Theorem 1 in Milgrom and Segal (2002)) yields

$$\frac{\mathrm{d}\overline{\Phi}(w)}{\mathrm{d}w} = -\mathrm{REnt}_{t_{n_m}}(\mathbb{Q}, \mathbb{P}) \text{ and hence } \mathbb{E}_{\mathbb{Q}}\left[\sum_{m=1}^{n_m} \langle \phi_m, X_{t_m} \rangle\right] = \overline{\Phi}(w) - w\frac{\mathrm{d}\overline{\Phi}(w)}{\mathrm{d}w}. \tag{111}$$

Similarly, because $\underline{\Phi}$ is concave in $w$, a symmetric argument applies to this case. In **Section 4**, these derivatives are computed by the central difference of $\overline{\Phi}$ and $\underline{\Phi}$ with respect to $w$. In **Section 4**, we use the central finite difference

$$\frac{\mathrm{d}\overline{\Phi}(w)}{\mathrm{d}w} \approx \frac{\overline{\Phi}(w + \Delta w) - \overline{\Phi}(w - \Delta w)}{2\Delta w} \text{ and } \frac{\mathrm{d}\underline{\Phi}(w)}{\mathrm{d}w} \approx \frac{\underline{\Phi}(w + \Delta w) - \underline{\Phi}(w - \Delta w)}{2\Delta w} \tag{112}$$

with $\Delta w = 0.001$, which is based on the computational results obtained in **Table 3**. Using a too small $\Delta w$ will result in a loss of precision.

**Table 3** The computed values of $\frac{\mathrm{d}\underline{\Phi}(w)}{\mathrm{d}w}$ at $w = 0.1$ against $\Delta w$

| $\Delta w$ | Value |
| ---: | ---: |
| 0.01 | 10324.98 |
| 0.001 | 10288.05 |
| 0.0001 | 10287.69 |
| 0.00001 | 10287.68 |

### B.4 Numerical verification

The backward computations of the Riccati equations in **Section 4.4.2** are performed with the time increment $1/24/80 = 0.000521$ (day) and the space increment 0.001 (km), which is sufficiently smaller than the support length $\Lambda = 0.06$ (km) of the test function. Halving the time increment changed $\mathrm{Rat}^*$ by 0.095% for $w = 0.3$ in the upper-bound case; therefore, the computational results obtained in the main text do not qualitatively change by using a finer computational resolution. **Fig. 8** shows that there is a good agreement between the forward result (**Appendix B.1**) and backward computations of eDNA concentrations, despite the finite support length $\Lambda$ used in the latter. Using a smaller value of $\Lambda$ is possible, while it requires a finer computational resolution to obtain comparable results.

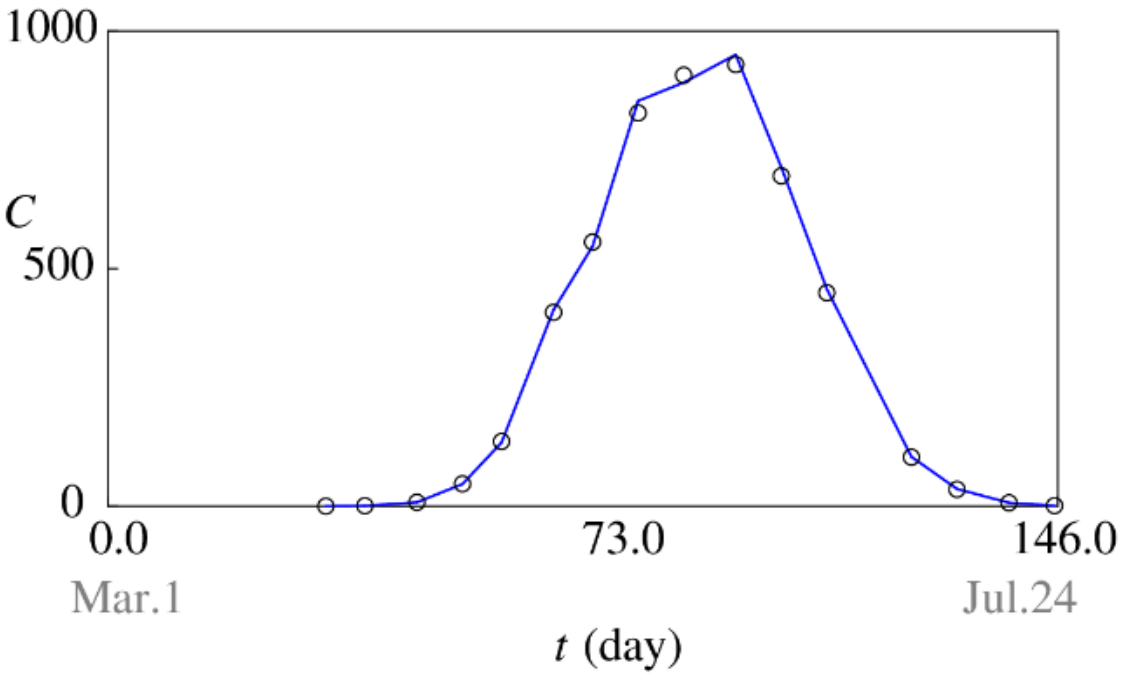

**Fig. 8** Comparison of the total average eDNA concentration (copies/mL) for all the observation points by the forward (black circles) and backward results (blue lines)

## C. Supplementary data

**Fig. 9** shows the flow velocity from March 1 to August 31 in 2025. **Fig. 10** compares the observed and fitted discharges and water depths in 2025. It suggests that formula (35) captures the discharge-water depth relationship and demonstrates particularly good performance for the upstream Hii River. We estimate the relationship (35) with the data before 2025 and estimate the velocity and cross-sectional area for the model in 2025. **Fig. 11** shows the cross-sectional area from March 1 to August 31 in 2025.

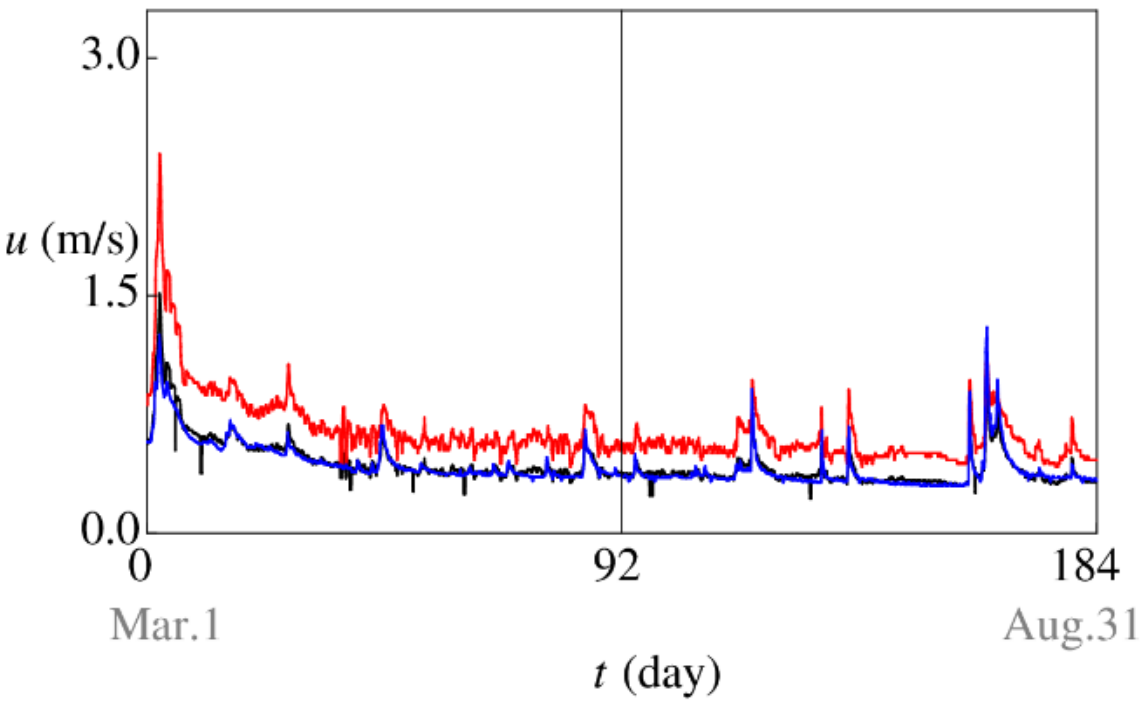

**Fig. 9** Flow velocity for the downstream Hii River (black), upstream Hii River (red), and Mitoya River (blue)

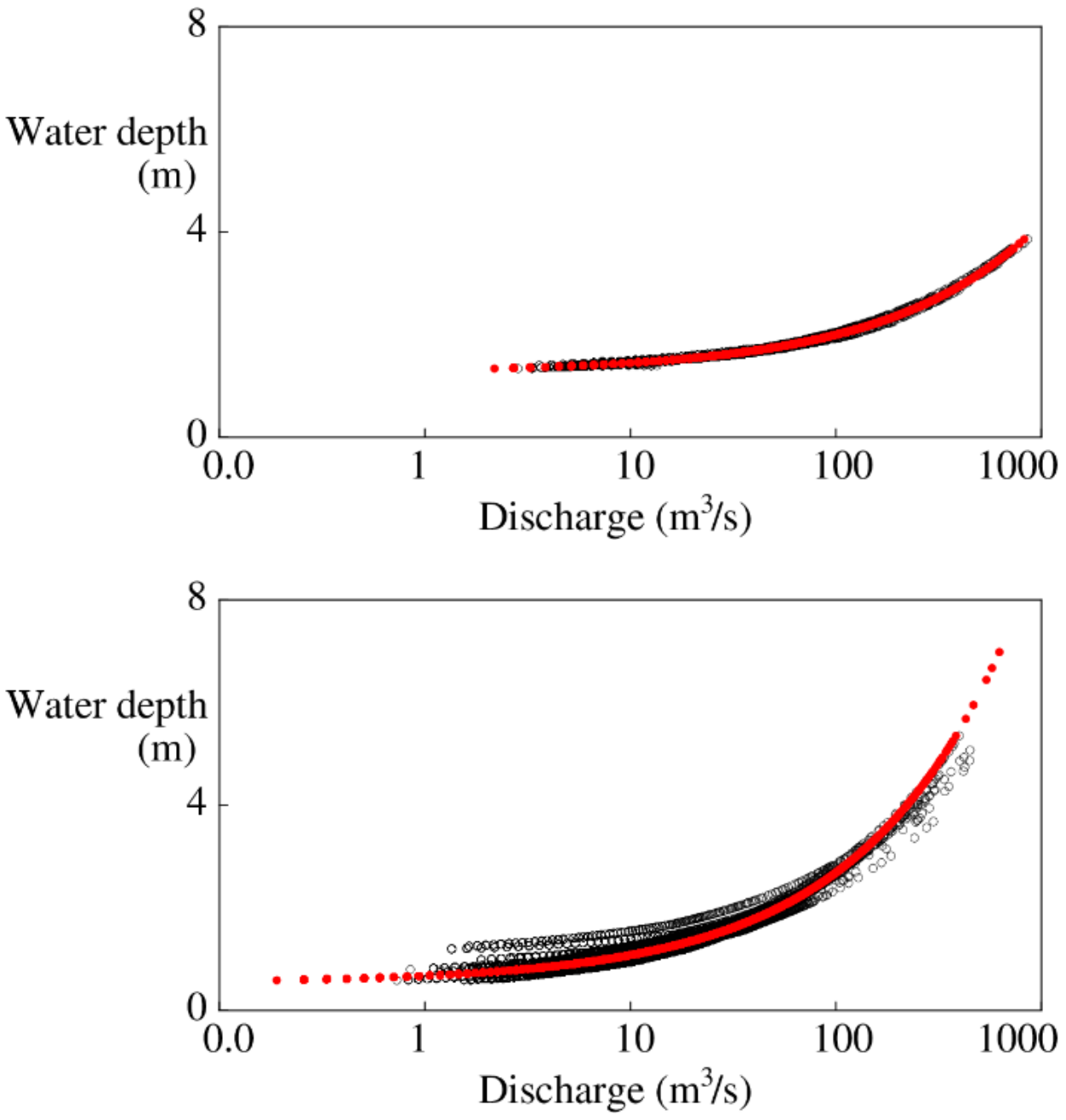

**Fig. 10** Comparison between the observed and fitted discharges and water depths in 2025: (a) upstream Hii River and (b) Mitoya River.

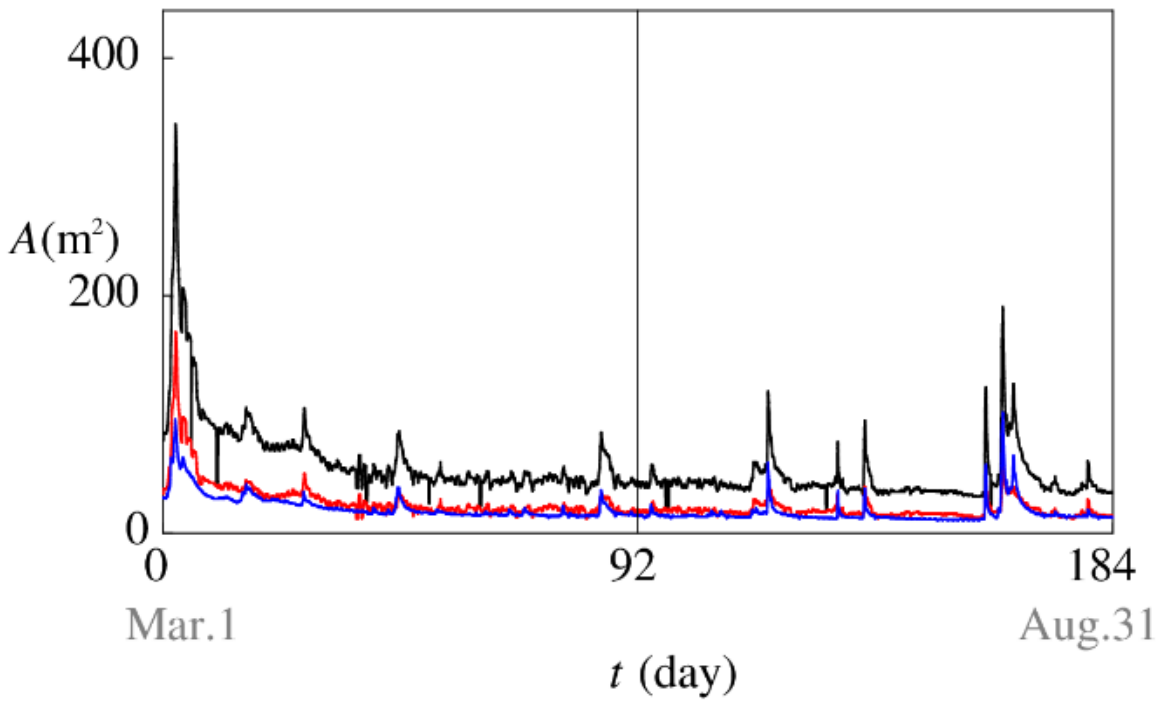

**Fig. 11** Cross-sectional area for the downstream Hii River (black), upstream Hii River (red), and Mitoya River (blue)